\documentclass[11pt,reqno]{amsart}
\usepackage[T1]{fontenc}
\usepackage{lmodern}
\usepackage{amsmath,amssymb,amsthm,mathtools}
\usepackage{tikz}
\usepackage{tikz-cd}
\tikzset{
    example vertex/.style={circle,draw,inner sep=1.2pt,minimum size=5mm},
    example arrow/.style={->,semithick}
}
\usepackage[a4paper,margin=30mm]{geometry}
\usepackage{microtype}
\usepackage[
    colorlinks=true,
    linkcolor=blue,
    citecolor=red,
    urlcolor=blue,
    pagebackref=true
]{hyperref}
\usepackage{bookmark}
\numberwithin{equation}{section}
\theoremstyle{plain}
\newtheorem{theorem}{Theorem}[section]
\newtheorem{proposition}[theorem]{Proposition}
\newtheorem{lemma}[theorem]{Lemma}
\newtheorem{corollary}[theorem]{Corollary}
\theoremstyle{definition}

\newtheorem{example}[theorem]{Example}
\newtheorem{remark}[theorem]{Remark}

\DeclareMathOperator{\Hom}{Hom}
\DeclareMathOperator{\End}{End}
\DeclareMathOperator{\Aut}{Aut}
\DeclareMathOperator{\proj}{proj}
\DeclareMathOperator{\add}{add}
\DeclareMathOperator{\rad}{rad}
\DeclareMathOperator{\thick}{thick}
\DeclareMathOperator{\Cone}{Cone}
\DeclareMathOperator{\coker}{coker}
\DeclareMathOperator{\codim}{codim}
\DeclareMathOperator{\Span}{span}
\DeclareMathOperator{\Krdim}{Krdim}
\DeclareMathOperator{\coKrdim}{coKrdim}
\DeclareMathOperator{\GL}{GL}
\renewcommand{\Im}{\operatorname{Im}}
\newcommand{\Kcat}{\mathcal K}
\newcommand{\Kl}{\mathcal K_\ell}
\newcommand{\ZZ}{\mathbb Z}
\newcommand{\RR}{\mathbb R}
\newcommand{\QQ}{\mathbb Q}
\newcommand{\quiver}{\mathbf{Q}}
\newcommand{\Fan}{\mathcal F}
\newcommand{\Gset}{\mathcal G}
\newcommand{\norm}[1]{\lVert#1\rVert_1}

\title[Finite determinacy for two-term complexes]{Finite determinacy for two-term complexes over completed basic algebras}
\author{Jiarui Fei}
\email{jiarui@sjtu.edu.cn}
\address{School of Mathematical Sciences, Shanghai Jiao Tong University, China}
\author{Mohamad Haerizadeh}
\email{hyrizadeh@ipm.ir}
\address{School of Mathematics, Institute for Research in Fundamental Sciences (IPM), P.O.~Box 19395-5746, Tehran, Iran}
\author{Toshiya Yurikusa}
\email{yurikusa@omu.ac.jp}
\address{Department of Mathematics, Osaka Metropolitan University, Osaka 558-8585, Japan}
\subjclass[2020]{16E35, 16G20, 16G10}
\keywords{Completed basic algebras, finite determinacy, truncations, silting theory, $g$-vectors, exchange triangles}
\date{\today}

\begin{document}

\begin{abstract}
We study two-term complexes of finitely generated projective modules
over completed basic algebras through their finite-dimensional radical
truncations. A two-term complex is determined up to homotopy equivalence
by a single such truncation if and only if its self-extension space is
finite-dimensional. In particular, every two-term presilting complex is
finitely determined. At every determining level, truncation recovers the
self-extension space. Moreover, a uniform determining level exists for
the additive closure of any two-term complex with finite-dimensional
self-extensions.

We prove that a two-term presilting complex is silting precisely when
the number of isomorphism classes of its indecomposable summands equals
the number of isomorphism classes of simple modules. The $g$-vector map
is injective on isomorphism classes of two-term presilting complexes,
and the associated cones form a unimodular simplicial fan. We recover
the presilting $g$-vectors and their cones from finite truncations and
characterize the real points of the intersection of the finite-level
fan supports that belong to the support over the completed algebra.
A basic two-term presilting complex admits a silting completion precisely
when the minimum $\ell^1$-norms of the $g$-vectors of complements of
its truncations remain bounded as the truncation level increases.
For any fixed $g$-vector
norm bound, truncation eventually induces a bijection on the isomorphism
classes of complements satisfying that bound. For a fixed completion of
an almost complete complex, the finite-level exchange coefficients are
nondecreasing, and a second completion exists precisely when they
stabilize. In this case, sufficiently high truncations preserve the
exchange triangle.
\end{abstract}
\maketitle
\tableofcontents
\section{Introduction}\label{sec:intro}

Two-term complexes of finitely generated projective modules provide
a natural setting for studying projective presentations from a
homological viewpoint. Indeed, a complex
\[
    P^{-1}\xlongrightarrow{d}P^0
\]
determines a projective presentation of its cokernel, while its
homotopy-theoretic properties allow one to study the differential
itself, its decompositions, and the rigidity of the presentation.
The theory of general presentations provides a framework for
studying spaces of such presentations and their canonical
decompositions \cite{DF15}. The class
$[P^0]-[P^{-1}]$ in the Grothendieck group of finitely generated
projective modules is the $g$-vector of $P$, called the
$\delta$-vector in \cite{DF15}. This viewpoint also connects
general presentations with $F$-polynomials, tropical
$F$-polynomials, and Newton polytopes
\cite{Fei23a,Fei23b}.

Among two-term complexes, presilting and silting complexes have
received particular attention. In the finite-dimensional setting,
basic two-term silting complexes correspond bijectively to support
$\tau$-tilting modules and, equivalently, to functorially finite
torsion classes \cite{AIR14}. More broadly, two-term silting complexes are related to
intermediate co-$t$-structures, simple-minded collections,
bounded $t$- and co-$t$-structures, reduction theory, and
semibricks \cite{IJY14,KY14,Jas15,Asai20}.

The $E$-invariant, introduced for representations of quivers with
potentials \cite{DWZ10} and later studied for projective
presentations and in the $\tau$-tilting setting \cite{DF15,AIR14},
relates rigidity to $g$-vectors. More precisely, for a two-term complex $P=(P^{-1}\xrightarrow{d}P^0)$ over a finite-dimensional algebra $A$, the space $E(d,d)$ identifies with $\Hom_{K^b(\proj A)}(P,P[1])$ \cite[Definition~3.3]{DF15}.

The geometry of $g$-vectors has been studied from several points of view. A simplicial complex of indecomposable $\delta$-vectors and its realization on the sphere appear in \cite[Section~6]{DF15}. For finite-dimensional algebras, the $g$-vector cones of two-term presilting complexes form a nonsingular fan \cite{DIJ19,AHIKM22}. Related work on canonical decompositions of $g$-vectors and the geometry of the associated cones includes \cite{HY25a,HY25b}. The nonsingular fan property also holds for algebras that are module-finite over $K[[t]]$ \cite{AY23}.

Related developments beyond the finite-dimensional
setting include the study of silting modules over arbitrary rings
\cite{AHMV16}, the two-term tilting theory of preprojective
algebras of non-Dynkin type \cite{KM22}, and mutation theory for
two-term silting complexes over algebras that are module-finite
over commutative Noetherian rings \cite{Kim24}. For complete path algebras,
Kaipel, Labardini-Fragoso, and Terland study silting mutations,
characterize when the corresponding mutation order is realized by a
finite-dimensional quotient, and investigate two-term silting
finiteness \cite{KLT26}.

We study two-term complexes over completed basic algebras. Each such algebra is the inverse limit of its finite-dimensional radical truncations. We ask when a single truncation determines a fixed two-term complex up to homotopy equivalence. Our results
fall into three parts.

First, we establish a finite-determinacy criterion for arbitrary
two-term complexes: a complex $P$ is determined, up to homotopy
equivalence, by a single sufficiently high radical truncation if and
only if its self-extension space in the homotopy
category is finite-dimensional. In particular, every two-term
presilting complex is finitely determined. We further establish the
recovery of self-extension spaces at determining levels and the existence
of a uniform determining level on the additive closure of a two-term
complex with finite-dimensional self-extensions.

Second, we establish structural results for two-term presilting complexes.
We prove that such a complex is
silting if and only if it is complete, establish the injectivity of the $g$-vector map, and show that the associated cones form a unimodular simplicial fan. We also describe how the $g$-vectors and cones can be recovered from the finite-dimensional levels,
and characterize the points in the intersection of the finite-level
supports that belong to the support over the completed algebra.

Third, we study the existence and behavior of silting
completions under truncation. For a basic two-term presilting
complex, we characterize the existence of a silting completion
in terms of the boundedness of the sequence of minimum
$\ell^1$-norms of the $g$-vectors of its finite-level
complements. We also recover all complements within a fixed
$g$-vector norm bound at sufficiently large levels and investigate
the behavior of exchange coefficients and establish the
compatibility of exchange triangles with sufficiently high
radical truncations.

\medskip

\noindent\textbf{Setting.}
We work over an algebraically closed field $K$. Let $\quiver$ be a
finite quiver with $n$ vertices, and let $\mathfrak m$ denote the
arrow ideal of the completed path algebra
$K\langle\!\langle\quiver\rangle\!\rangle$. Consider the algebra
\[
    A=K\langle\!\langle\quiver\rangle\!\rangle/I,
    \qquad J=\rad A,
    \qquad A_\ell=A/J^\ell\quad(\ell\ge2),
\]
where $I\subseteq\mathfrak m^2$ is a closed two-sided ideal.
Then $A$ is complete and separated with respect to the
$J$-adic topology, and the canonical homomorphism
\[
    A\longrightarrow\varprojlim_{\ell\ge2}A_\ell
\]
is an isomorphism. Moreover, each $A_\ell$ is a
finite-dimensional basic algebra with $n$ simple modules.

Let $\proj A$ denote the category of finitely generated projective
left $A$-modules, and similarly for $A_\ell$. We set
\[
    \Kcat=K^b(\proj A),
    \qquad
    \Kl=K^b(\proj A_\ell).
\]
For a complex $X\in\Kcat$, its $\ell$-th $J$-adic truncation is
\[
    X_\ell=A_\ell\otimes_A X\simeq X/J^\ell X,
\]
where the tensor product is computed degreewise. The same
notation is used for morphisms: if $f:M\to N$ is a morphism
between finitely generated projective $A$-modules, then
$f_\ell=A_\ell\otimes_A f$ denotes its induced morphism after
truncation.

We focus on two-term complexes, by which we mean complexes
concentrated in degrees $-1$ and $0$. We call such a complex
$P$ \emph{presilting} if
\[
    \Hom_{\Kcat}(P,P[1])=0,
\]
and \emph{silting} if, in addition,
$\thick(P)=\Kcat$, where $\thick(P)$ denotes the smallest full
triangulated subcategory containing $P$ and closed under isomorphisms
and direct summands. We denote by $\add P$ the full subcategory of
direct summands of finite direct sums of copies of $P$. A complex is
called \emph{basic} if its indecomposable direct summands are pairwise
non-isomorphic. A two-term presilting complex is called
\emph{complete} if it has exactly $n$ isomorphism classes of
indecomposable direct summands.

\medskip

\noindent\textbf{Finite determinacy and silting theory over $A$.}
Our first main result characterizes finite determinacy in terms of
the self-extension space.

\begin{theorem}[Finite determinacy]\label{thm:finite-determinacy}
    Let $P\in\Kcat$ be a two-term complex. The following conditions are equivalent.
    \begin{enumerate}
        \item[$(i)$] $\dim_K\Hom_{\Kcat}(P,P[1])<\infty$.
        \item[$(ii)$] There is an integer $N(P)\geq2$ such that, for every $\ell\geq N(P)$ and every two-term complex $X\in\Kcat$,
              $X_\ell\simeq P_\ell$ in $\Kl$ implies $X\simeq P$ in $\Kcat$.
    \end{enumerate}
    Any integer $N(P)$ satisfying $(ii)$ is called a determining level
    for $P$. At every determining level $N$, truncation induces an isomorphism
    \[
        \Hom_{\Kcat}(P,P[1])\xrightarrow{\simeq}
        \Hom_{\mathcal K_N}(P_N,P_N[1]).
    \]
    In particular, every two-term presilting complex is finitely determined, i.e., satisfies condition $(ii)$.
\end{theorem}

The bound $N(P)$ is uniform over all two-term complexes
$X$; in particular, no finiteness assumption is imposed on
$\Hom_{\Kcat}(X,X[1])$. For matrices over formal power series rings over a field of characteristic zero, the corresponding criterion for finite determinacy under left and right changes of basis follows from \cite[Proposition~3.19]{BK19}. Our proof studies the linearization of the
change-of-basis action on the differential of $P$.
Finite-dimensionality of $\Hom_{\Kcat}(P,P[1])$ implies that the image of this linearization is open. Using a continuous right inverse on the image, we remove sufficiently high-order perturbations by successive changes of basis that converge in the $J$-adic topology.
Conversely, comparison of the codimensions of the orbits at a
determining level and at every higher level shows that finite determinacy
forces the self-extension space to be finite-dimensional and that the
canonical map on self-extension spaces at the determining level is
an isomorphism.

Furthermore, we prove that, if $T$ is a two-term complex with
finite-dimensional self-extension space, there is a determining level
common to all objects in $\add T$ (Proposition~\ref{thm:additive-determinacy}).
Example~\ref{ex:skew-jet-order} shows that stabilization of the
self-extension spaces does not imply finite determinacy at the same
level. Assuming that $K$ contains an element of infinite multiplicative
order, we construct indecomposable complexes $P^{(d)}$, $d\ge1$, with
fixed projective terms over a fixed completed basic algebra. Their
two-dimensional self-extension spaces are recovered at level $2$,
whereas their least determining levels are $d+2$.
For a minimal two-term complex with a known determining level,
Corollary~\ref{cor:smaller-level} establishes a criterion for deciding
whether a smaller level is determining by comparing the dimensions
of the self-extension spaces of all lifts to the known level.

We next address the generation problem. For
finite-dimensional algebras, a two-term presilting complex is
silting if and only if it is complete
\cite[Proposition~3.3(b)]{AIR14}. We prove that the same
criterion holds for completed basic algebras.

\begin{theorem}[Complete presilting complexes]\label{thm:complete-silting}
    A two-term presilting complex in $\Kcat$ is silting if and only if it is complete.
\end{theorem}

Having characterized silting complexes in terms of
completeness, we turn to the $g$-vectors of two-term presilting
complexes and the geometry they determine. The vertex idempotents
identify $K_0(\proj A)$ with $\ZZ^{\quiver_0}$. For a two-term
complex $P=(P^{-1}\xrightarrow{d}P^0)$, set
\[
    g(P):=[P^0]-[P^{-1}]\in K_0(\proj A)\simeq\ZZ^{\quiver_0}.
\]
In the finite-dimensional setting, the
correspondence between basic two-term presilting complexes and
basic $\tau$-rigid pairs identifies the injectivity of the
$g$-vector map with the corresponding result for $\tau$-rigid pairs
\cite[Theorem~5.5]{AIR14}. For completed Jacobian algebras, injectivity
also follows from Plamondon's result on rigid objects
\cite[Proposition~3.1]{Pla11}, since the index of a two-term complex
with respect to $A$ is its $g$-vector. We establish injectivity for
all completed basic algebras considered here.

\begin{theorem}[$g$-vector injectivity]\label{thm:g-injective}
    If $P,Q\in\Kcat$ are two-term presilting complexes with $g(P)=g(Q)$, then $P\simeq Q$.
\end{theorem}

For a basic two-term presilting complex $P=\bigoplus_{i=1}^sP_i$,
with indecomposable summands $P_i$, define
\[
    C(P):=\sum_{i=1}^s\RR_{\geq0}g(P_i)
    \subseteq\RR^{\quiver_0},
    \qquad C(0)=\{0\}.
\]
Our next result establishes both the unimodularity of these cones
and the description of their intersections.

\begin{theorem}[$g$-vector fan]\label{thm:gfan}
    Let $P=\bigoplus_{i=1}^sP_i$ be a basic two-term presilting complex, with each $P_i$ indecomposable. Then $g(P_1),\ldots,g(P_s)$ extend to a $\ZZ$-basis of $\ZZ^{\quiver_0}$. If $Q$ is another basic two-term presilting complex and $W$ is the maximal common direct summand of $P$ and $Q$, then
    \[
        C(P)\cap C(Q)=C(W).
    \]
    Consequently, the cones $C(P)$ form a unimodular simplicial fan in $\RR^{\quiver_0}$, which need not be complete.
\end{theorem}

\medskip

\noindent\textbf{Recovery from truncations.}
We now turn to the recovery of presilting data from the
finite-dimensional radical truncations. Using the vertex
idempotents, we identify $K_0(\proj A)$ and $K_0(\proj A_\ell)$,
for every $\ell\ge2$, with the same lattice
$\ZZ^{\quiver_0}$. Let $\Gset(A)$ denote the set of $g$-vectors
of two-term presilting complexes over $A$, not necessarily basic,
and let $\Fan(A)$ denote the collection of cones $C(P)$
associated with basic two-term presilting complexes $P$. We use
the same notation for the corresponding objects over $A_\ell$.
For any collection $\mathcal C$ of cones, the support of $\mathcal C$ is defined to be the union of its cones,
$|\mathcal C|:=\bigcup_{C\in\mathcal C}C$.
We prove (Theorems~\ref{thm:presilting-classes} and
\ref{thm:persistent-cones}) that
\[
    \Gset(A)=\bigcap_{\ell\geq2}\Gset(A_\ell),
    \qquad
    \Fan(A)=\liminf_{\ell\to\infty}\Fan(A_\ell)
    =\limsup_{\ell\to\infty}\Fan(A_\ell),
\]
where $\liminf$ consists of the cones occurring at every
sufficiently large level and $\limsup$ consists of the cones
occurring at arbitrarily large levels. In words, a $g$-vector
lies in $\Gset(A)$ precisely when it lies in $\Gset(A_\ell)$ for
every $\ell\ge2$, and a cone lies in $\Fan(A)$ precisely when it
occurs at arbitrarily large finite levels, in which case it occurs
at every sufficiently large level.

For $v\in\RR^{\quiver_0}$, denote its $\ell^1$-norm by
$\norm{v}=\sum_{i\in\quiver_0}|v_i|$.
These recovery statements are uniform on bounded subsets: for every
$r\ge0$, a single level suffices for all $g$-vectors of $\ell^1$-norm
at most $r$, and likewise for all cones whose primitive integral ray
generators have $\ell^1$-norm at most $r$. We also identify the
rational points of the support of $\Fan(A)$ with the rational points
that belong to every finite-level support
(Corollary~\ref{cor:rational-support}):
\[
    |\Fan(A)|\cap\QQ^{\quiver_0}
    =
    \left(\bigcap_{\ell\ge2}|\Fan(A_\ell)|\right)
    \cap\QQ^{\quiver_0}.
\]
The same corollary shows that, for an arbitrary real point belonging
to every finite-level support, the smallest cones containing it
at the finite levels form a decreasing sequence. The point belongs
to $|\Fan(A)|$ if and only if these cones eventually stabilize, or,
equivalently, if the sums of the norms of their primitive integral
ray generators are bounded.

\medskip

\noindent\textbf{Completions and mutation.}
The preceding results provide the geometric and finite-level
tools for studying silting completions. We first characterize the
existence of a silting completion of a basic two-term presilting
complex over $A$ by the boundedness of the sequence of minimum
$\ell^1$-norms of the $g$-vectors of its finite-level complements.
We then consider almost complete presilting complexes and study
the behavior of their second complements and the associated
exchange triangles.

For a basic two-term presilting complex $U$, a
\emph{completion} means a basic two-term silting complex of
the form $U\oplus V$; the complex $V$ is called a
\emph{complement} of $U$ and is allowed to be zero. The same
terminology is used over $A_\ell$. By
Proposition~\ref{prop:summands}, there is an $m$ such that $U_\ell$
is basic with the same number of indecomposable summands as $U$ for
all $\ell\ge m$. For $\ell\ge m$, let $b_\ell(U)$ be the minimum of
$\norm{g(V)}$ over complements $V\in\Kl$ of $U_\ell$ over
$A_\ell$, and let $b_A(U)$ be the analogous minimum over
complements of $U$ over $A$, with the minimum of the empty set
understood to be $+\infty$. We prove
(Theorem~\ref{thm:bounded-completion}) that $b_\ell(U)$ is nondecreasing
for $\ell\ge m$ and that
\[
    \lim_{\ell\to\infty}b_\ell(U)=b_A(U).
\]
Consequently, $U$ has a silting completion over $A$ if
and only if the minimum norms of the $g$-vectors of its
finite-level complements remain bounded. In this case,
the sequence is eventually constant; otherwise, it tends
to $+\infty$. More generally, for each fixed $g$-vector norm bound,
truncation induces a bijection on the isomorphism classes of
complements satisfying that bound for every sufficiently large level.
Example~\ref{ex:no-completion} exhibits an almost complete
two-term presilting complex with no two-term silting completion,
for which $b_\ell(U)=\ell$ for every $\ell\ge2$.

We next consider almost complete two-term presilting
complexes, namely, basic ones with exactly $n-1$
indecomposable summands. By means of the fan theorem, we show that
such a complex has at most two non-isomorphic basic two-term
silting completions (Corollary~\ref{cor:two}); this recovers a
result of Kimura \cite[Lemma~2.10(b)]{Kim24}. Consider one completion
$X\oplus U$, where $U=\bigoplus_{i=1}^{n-1}U_i$ and $X$ is
indecomposable. For all sufficiently large $\ell$, the truncation
$U_\ell$ is almost complete and, by
\cite[Corollary~3.8(a)]{AIR14}, has exactly one other
complement besides $X_\ell$, which we denote by $Y^{(\ell)}$.
There are unique nonnegative integers $a_i(\ell)$ such that
\[
    g(Y^{(\ell)})
    =-g(X)+\sum_{i=1}^{n-1}a_i(\ell)g(U_i),
\]
and each sequence $a_i(\ell)$ is nondecreasing
(Theorem~\ref{thm:exchange-coefficients}). We prove
(Corollary~\ref{cor:second-complement}) that a second,
non-isomorphic completion over $A$ exists if and only if all these
sequences are eventually constant. In this case, the second complement
$Y$ satisfies $Y_\ell\simeq Y^{(\ell)}$ for every sufficiently large
$\ell$. Otherwise, $\norm{g(Y^{(\ell)})}$ tends to $+\infty$.

When two distinct completions exist, the mutation theorem
\cite[Theorem~1.3]{Kim24} identifies them, after relabeling,
as the Bongartz and Bongartz co-completions, with the latter
an irreducible left mutation of the former. We identify the middle
term of the resulting exchange triangle through the limiting
exchange coefficients and prove that, after every sufficiently
high radical truncation, the triangle is an exchange triangle for
the corresponding finite-dimensional silting complexes
(Theorem~\ref{thm:exchange-triangles}).

\medskip

\noindent\textbf{Organization.}
Section~\ref{sec:prelim} collects the topological and algebraic
preliminaries, and Section~\ref{sec:finite} proves finite
determinacy, establishes the uniform determining-level result, and
studies least determining levels. Section~\ref{sec:silt} establishes the criterion for a
complete presilting complex to be silting and develops the
$g$-vector theory and its associated fan.
Section~\ref{sec:recovery} studies the recovery of presilting
classes, cones, and supports from the radical truncations. Finally,
Section~\ref{sec:mutation} concerns silting completions, second
complements, and exchange triangles.

\section{Topological and algebraic preliminaries}\label{sec:prelim}
This section collects the topological and algebraic results used in the
finite-determinacy argument. We first study the $J$-adic topology on
Hom-spaces between finitely generated projective $A$-modules. In
particular, we establish their linear compactness and show that
isomorphisms between their truncations lift to isomorphisms over $A$.
We then prove that continuous surjections between linearly compact
vector spaces admit continuous right inverses, and establish a
closed-image theorem together with an openness criterion. The final two
subsections concern minimal complexes and the behavior of the
presilting condition under truncation.

\subsection{Projective modules and filtered Hom-spaces}
We retain the notation of Section~\ref{sec:intro}. By construction,
$A$ is complete and separated for the $J$-adic topology:
\[
	A\simeq\varprojlim_{\ell\ge2}A_\ell,
	\qquad\bigcap_{\ell\ge2}J^\ell=0.
\]
The radical $J$ is the image of $\mathfrak m$ in $A$, so
\[
	A_\ell\simeq
	K\langle\!\langle\quiver\rangle\!\rangle/(I+\mathfrak m^\ell).
\]
The quotient $K\langle\!\langle\quiver\rangle\!\rangle/\mathfrak m^\ell$
is spanned by the finitely many paths of length less than $\ell$;
hence, $A_\ell$ is finite-dimensional over $K$. Every finite-dimensional basic $K$-algebra is complete for its radical-adic topology, since its radical is nilpotent; in particular, each $A_\ell$ is itself a completed basic $K$-algebra. Since $A$ is
$J$-adically complete and each $A/J^\ell$ is finite-dimensional,
$A$ is semiperfect and $\proj A$ is
Krull--Schmidt by \cite[Lemma~4.3]{KM22}. Moreover,
$\Kcat$ is Krull--Schmidt by
\cite[Corollary~4.6(b)]{KM22}.

Let $\{e_1,\ldots,e_n\}$ be a complete set of primitive orthogonal
idempotents of $A$. Since $A$ is basic, the modules
$Ae_1,\ldots,Ae_n$ form a complete set of pairwise non-isomorphic
indecomposable finitely generated projective $A$-modules.
Consequently, every $P\in\proj A$ has a decomposition
\[
	P\simeq\bigoplus_{i=1}^n(Ae_i)^{a_i}
\]
for uniquely determined integers $a_i\geq0$. The same description
holds over each $A_\ell$, with $A_\ell e_i$ in place of $Ae_i$,
and the truncation functor sends $Ae_i$ to $A_\ell e_i$.

Equip $K$ with the discrete topology.
Let $V$ be a $K$-vector space equipped with a decreasing filtration of $K$-vector subspaces
\[
	V=F^0 V\supseteq F^1 V\supseteq F^2 V\supseteq\cdots.
\]
We endow $V$ with the linear topology for which the subspaces
$F^rV$ form a neighborhood basis at zero. Thus, the cosets
$v+F^rV$ form a neighborhood basis at each $v\in V$. Each $F^rV$
is both open and closed: it is open by construction, and its
complement is a union of its other (open) cosets.

We call $V$ \emph{separated} if
\[
	\bigcap_{r\geq0}F^rV=0,
\]
and \emph{complete} if the canonical map
\[
	V\longrightarrow\varprojlim_{r\geq0}V/F^rV,
\qquad v\longmapsto(v+F^rV)_{r\geq0},
\]
is surjective. This map is injective precisely when $V$ is
separated. Hence, $V$ is complete and separated if and only if this
map is an isomorphism of topological $K$-vector spaces, where the
inverse limit is equipped with its inverse limit topology.

We call $V$ \emph{linearly compact} if it satisfies any of the
following equivalent conditions; see \cite[§9--11]{Kot69} or
\cite{Die51}.
\begin{itemize}
	\item It is separated, and every family of closed affine subspaces
	      (that is, translates of linear subspaces) of $V$ having the
	      finite intersection property has nonempty intersection.
	\item It is complete and separated, and every open subspace of $V$
	      has finite codimension.
	\item It is isomorphic, as a topological $K$-vector space, to an
	      inverse limit of finite-dimensional discrete $K$-vector
	      spaces.
\end{itemize}

\begin{lemma}\label{lem:closed-subspace-linearly-compact}
	Let $H$ be a linearly compact $K$-vector space, and let
	$W$ be a closed linear subspace of $H$. Then $W$ is
	linearly compact with respect to the subspace topology.
\end{lemma}

\begin{proof}
	Let $U$ be an open linear subspace of $H$. The subspace
	$W\cap U$ is open in $W$, and
	\[
		W/(W\cap U)\simeq(W+U)/U.
	\]
	The latter is a subspace of the finite-dimensional space $H/U$,
	and hence is finite-dimensional. Since $W$ is closed in the
	complete and separated space $H$, it is itself complete and
	separated. Moreover, as $U$ ranges over the open linear
	subspaces of $H$, the subspaces $W\cap U$ form a neighborhood
	basis of zero in $W$. Therefore,
	\[
    W\simeq
    \varprojlim_{\substack{U\leq H\\\text{ open}}}
    W/(W\cap U).
\]
	with finite-dimensional discrete quotients. Hence, $W$ is
	linearly compact.
\end{proof}

For $P,Q\in\proj A$, define
\[
	F^r\Hom_A(P,Q)
	=\{u\in\Hom_A(P,Q)\mid \Im(u)\subseteq J^rQ\},
	\qquad(r\ge 0),
\]
where $J^0=A$.
These $K$-subspaces form a decreasing filtration and yield a fundamental system of neighborhoods of zero, thereby defining a linear topology on $\Hom_A(P,Q)$.
With respect to this topology, a sequence $\{u_n\}_{n\ge 1}$ converges to zero if and only if, for every $r\ge 0$, there exists a positive integer $N_r$ such that
\[
	n\ge N_r\implies
	\Im(u_n)\subseteq J^rQ.
\]
Equivalently, $u_n\to 0$ means that the image of $u_n$ eventually lies in $J^rQ$, for every $r\ge0$.

\begin{lemma}\label{lem:linear-compact}
	Let $P,Q,T\in\proj A$, and equip their Hom-spaces with the filtrations defined above.
	\begin{itemize}
		\item[$(1)$]
		      The Hom-space $\Hom_A(P,Q)$ is complete, separated, and linearly compact.
		      For every $\ell\ge 2$, the canonical quotient map induces an isomorphism
		      \begin{equation}\label{eq:hom-truncation}
			      \Hom_A(P,Q)\big/F^\ell\Hom_A(P,Q)
			      \xrightarrow{\simeq}
			      \Hom_{A_\ell}(P_\ell,Q_\ell).
		      \end{equation}
		      In particular, $\Hom_A(P,Q)\big/F^\ell\Hom_A(P,Q)$ is finite-dimensional over $K$.
		\item[$(2)$]
		      For all $\ell,\ell'\ge 0$,
		      \begin{equation}\label{eq:filtration-product}
			      F^\ell\Hom_A(Q,T)\circ F^{\ell'}\Hom_A(P,Q)
			      \subseteq
			      F^{\ell+\ell'}\Hom_A(P,T).
		      \end{equation}
		\item[$(3)$]
		      Every element of
		      $1_P+F^1\End_A(P)$
		      is invertible in $\End_A(P)$.
		\item[$(4)$]
		      For each $\ell\ge 2$, every lift of an isomorphism $P_\ell\xrightarrow{\simeq}Q_\ell$
		      is an isomorphism $P\xrightarrow{\simeq}Q$.
	\end{itemize}
\end{lemma}
\begin{proof}
	$(1)$ We first prove \eqref{eq:hom-truncation}.
	Since $P$ is projective, the quotient map $Q\to Q_\ell$ induces
	a surjection
	\[
		\Hom_A(P,Q)\longrightarrow\Hom_A(P,Q_\ell).
	\]
	The kernel consists of the $A$-linear maps whose images lie in $J^\ell Q$,
	so it is exactly $F^\ell\Hom_A(P,Q)$.
	Also, every $A$-linear map $P\to Q_\ell$ vanishes on $J^\ell P$.
	It therefore factors uniquely through an $A_\ell$-linear map
	$P_\ell\to Q_\ell$.
	This proves \eqref{eq:hom-truncation}.

	Using the isomorphism \eqref{eq:hom-truncation}, we prove linear compactness.
	First, we know that the Hom-space on the right-hand side is finite-dimensional, so is the quotient on the left-hand side.
	We next check completeness and separatedness.
	Since $Q$ is finitely generated and projective, there exists a positive integer $m$ such that it is a direct summand of $A^m$.
	Let $e:A^m\to A^m$ be the corresponding projection, so that
	$e^2=e$ and $\Im(e)=Q$.
	Since $e$ is $A$-linear, we have
	$e(J^rA^m)\subseteq J^rA^m$ for every $r$.
	Hence, $e$ is continuous for the $J$-adic topology.
	The map $1-e$ is also continuous, so its kernel $Q$ is closed in
	$A^m$.
	Since $A^m$ is complete and separated, we conclude that $Q$ with the subspace topology is complete and separated as well.
	Moreover,
	\[
		Q\cap J^rA^m=J^rQ.
	\]
	The inclusion $J^rQ\subseteq Q\cap J^rA^m$ follows from
	$Q\subseteq A^m$.
	For the reverse inclusion, let $x\in Q\cap J^rA^m$.
	Then $x=e(x)\in e(J^rA^m)=J^rQ$.
	This equality shows that the induced topology on $Q$ is exactly
	its $J$-adic topology. Therefore,
	\begin{equation}\label{eq:iso-limit}
		Q\simeq\varprojlim_{\ell\ge2}Q_\ell.
	\end{equation}

	Now let $(u_\ell)_{\ell\geq 2}$ be a compatible family with
	$u_\ell\in\Hom_A(P,Q_\ell)$.
	By \eqref{eq:iso-limit}, for each $x\in P$, the compatible family $(u_\ell(x))_{\ell\geq 2}$ determines a
	unique element $u(x)\in Q$.
	This defines a map $u:P\to Q$.
	For $x,y\in P$ and $a\in A$, the elements
	\[
		u(x+y)-u(x)-u(y),\qquad u(ax)-a\,u(x)
	\]
	have zero image in every $Q_\ell$, since each $u_\ell$ is
	$A$-linear.
	Both elements are therefore zero because
	$\bigcap_{\ell\ge2}J^\ell Q=0$.
	Thus, $u$ is $A$-linear.
	It is the unique map whose induced map on each truncation is $u_\ell$.
	Together with \eqref{eq:hom-truncation}, this yields
	\[
		\Hom_A(P,Q)
		\simeq\varprojlim_{\ell\ge2}
		\Hom_A(P,Q)/F^\ell\Hom_A(P,Q).
	\]
	This is also a topological isomorphism.
	Indeed, the kernels of the canonical maps to the truncations
	\[
		\Hom_A(P,Q)\longrightarrow
		\Hom_{A_\ell}(P_\ell,Q_\ell)
	\]
	are exactly the
	subspaces $F^\ell\Hom_A(P,Q)$, which form a neighborhood basis
	of zero.
	Thus, $\Hom_A(P,Q)$ is complete and separated.
	The quotients are finite-dimensional, as shown above, so it is also
	linearly compact.

	$(2)$ To prove \eqref{eq:filtration-product}, let
	$u\in F^{\ell'}\Hom_A(P,Q)$ and $v\in F^\ell\Hom_A(Q,T)$.
	By $A$-linearity,
	\[
		vu(P)\subseteq v(J^{\ell'}Q)=J^{\ell'}v(Q)
		\subseteq J^{\ell'}J^{\ell}T=J^{\ell+\ell'}T.
	\]
	This is the required inclusion.

	$(3)$ Let $a\in F^1\End_A(P)$. By $(2)$, we have
	$a^n\in F^n\End_A(P)$ for every $n\ge1$.
	By separatedness, $\bigcap_{\ell\ge2}F^{\ell}\End_A(P)=0$. Thus, $a^n\to 0$.
	Completeness implies that the geometric series below converges to
	an inverse of $1_P+a$:
	\[
		(1_P+a)^{-1}=\sum_{n\ge0}(-a)^n.
	\]

	$(4)$ Let $f_\ell:P_\ell\to Q_\ell$ be an isomorphism.
	By \eqref{eq:hom-truncation}, we can lift $f_\ell$ and its inverse
	to maps $f:P\to Q$ and $g:Q\to P$.
	Since the maps they induce on the truncations are inverse to each other,
	\[
		gf-1_P\in F^\ell\End_A(P),
		\qquad
		fg-1_Q\in F^\ell\End_A(Q).
	\]
	Hence, both $gf$ and $fg$ are invertible
	by $(3)$.
	The map $(gf)^{-1}g$ is a left inverse of $f$, and $g(fg)^{-1}$ is
	a right inverse.
	A left inverse and a right inverse must agree, so $f$ is an
	isomorphism lifting $f_\ell$.
\end{proof}

\subsection{Continuous linear right inverses}
We next recall the splitting property of linearly compact vector spaces; see, for example, \cite[§10]{Kot69} or \cite[Proposition~24.8]{BH96}.

\begin{lemma}\label{lem:split}
	Let $t:E\to F$ be a continuous surjective $K$-linear map between
	linearly compact $K$-vector spaces.
	Then there is a continuous $K$-linear map $s:F\to E$ such that
	$t\circ s=1_F$.
\end{lemma}

\begin{proof}
	We prove the lemma by passing to continuous duals. We first recall the
	basic properties of the continuous dual of a linearly compact vector space,
	in particular that continuous linear forms separate points and recover
	vectors via the canonical evaluation map. We then split the injective dual map
	$t^{\vee}: F^{\vee}\to E^{\vee}$ and use this splitting to construct the desired continuous right inverse of $t$.

	\smallskip
	\noindent\emph{Step 1: Continuous linear forms and open subspaces.}
	Let $V$ be a linearly compact $K$-vector space, and let
	$\mathcal U(V)$ denote the set of all open linear subspaces of $V$ of
	finite codimension. Since $V$ is an inverse limit of finite-dimensional
	discrete $K$-vector spaces, the subspaces in $\mathcal U(V)$ form a fundamental system of neighborhoods of zero. Moreover, $V$ is complete and separated, and hence the canonical map
	\[
		V\longrightarrow
		\varprojlim_{U\in\mathcal U(V)}V/U
	\]
	is an isomorphism of topological $K$-vector spaces.

	The continuous dual of $V$ is the vector space
	\[
		V^\vee:=\Hom_{K,\mathrm{cont}}(V,K).
	\]
	Its elements are called continuous linear forms.
	A linear form $\lambda:V\to K$ is continuous if and only if
	$\ker\lambda$ is open.
	Indeed, if $\lambda$ is continuous, then
	$\ker\lambda=\lambda^{-1}(\{0\})$ is open because $K$ is discrete.
	Conversely, if the kernel is open, then every nonempty fiber
	$\lambda^{-1}(\{c\})$, with $c\in K$, is a
	translate of the kernel, and hence is open by definition.
	Thus, $\lambda$ is continuous.

	It follows that every continuous linear form vanishes on some
	$U\in\mathcal U(V)$.
	For each such $U$, set
	\[
		D_U:=\{\lambda\in V^\vee\mid \lambda(U)=0\}.
	\]
	Composition with the quotient map $V\to V/U$ yields an isomorphism of vector spaces
	\[D_U\simeq\Hom_K(V/U,K)=(V/U)^\vee.\]
	In particular, $D_U$ is finite-dimensional, and
	\[
		V^\vee=\bigcup_{U\in\mathcal U(V)}D_U.
	\]

	If $\lambda_1,\ldots,\lambda_m$ is a basis of $D_U$, then the corresponding linear forms on $V/U$ form a basis of $(V/U)^\vee$. Hence,
	\[
		U=\bigcap_{i=1}^m\ker\lambda_i.
	\]
	Conversely, the common kernel of finitely many continuous linear
	forms is open.
	Thus, the common kernels of finite families of continuous linear forms yield a neighborhood basis of zero in $V$.
	Since $V$ is separated,
	\[
		\bigcap_{U\in\mathcal U(V)}U=0.
	\]
	Therefore, if $\lambda(v)=0$ for every $\lambda\in V^\vee$, then
	$v=0$.
	In other words, continuous linear forms separate the points of $V$.

	\smallskip
	\noindent\emph{Step 2: Recovering vectors from the values of linear forms.}
	We claim that the canonical evaluation map
	\[
		\eta_V:V\longrightarrow\Hom_K(V^\vee,K),
		\qquad \eta_V(v)(\lambda)=\lambda(v),
	\]
	is a linear isomorphism.
	Its injectivity follows from the fact that continuous linear forms separate the points of $V$, as shown in Step 1.

	To prove surjectivity, consider $\varphi\in\Hom_K(V^\vee,K)$.
	For each $U\in\mathcal U(V)$, the restriction $\varphi{|_{D_U}}$ corresponds to a unique element $v_U\in V/U$, under the identification $D_U\simeq\Hom_K(V/U,K)$.
	Thus,
	\[
		\varphi(\lambda)=\bar\lambda_U(v_U),
		\qquad
		(\lambda\in D_U),
	\]
	where $\bar\lambda_U: V/U\to K$ is the linear form induced by $\lambda$.

	We check that the elements $v_U$ are compatible.
	For $U\supseteq U'\in\mathcal{U}(V)$, we know that $D_U\subseteq D_{U'}$ and $\overline{\lambda}_Uq=\overline{\lambda}_{U'}$, where $q:V/U'\rightarrow V/U$ is the canonical map.
	Thus, by definition, we obtain
	\[
		\bar\lambda_{U}q(v_{U'})=
		\bar\lambda_{U'}(v_{U'})
		=\varphi(\lambda)
		=\bar\lambda_{U}(v_U),
		\qquad(\lambda\in D_U).
	\]
	Since linear forms on the finite-dimensional space $V/U$ separate points, we conclude that $q(v_{U'})=v_U$.
	The inverse-limit description of $V$ therefore determines a unique
	$v\in V$ whose image in each $V/U$ is $v_U$.
	Since every $\lambda\in V^\vee$ belongs to some $D_U$,
	\[
		\varphi(\lambda)=\bar\lambda_U(v_U)=\lambda(v).
	\]
	Thus, $\varphi=\eta_V(v)$, which proves the claim.

	\smallskip
	\noindent\emph{Step 3: Construction of $s$.}
	We now return to the map $t:E\to F$.
	Composition with $t$ induces a linear map
	\[
		t^\vee:F^\vee\longrightarrow E^\vee,
		\qquad \mu\longmapsto\mu t.
	\]
	This map is well-defined because the composition of continuous maps is continuous.
	Moreover, the surjectivity of $t$ implies that $t^\vee$ is injective. Thus, it admits a (surjective) $K$-linear left inverse $r:E^{\vee}\to F^{\vee}$.
	For $y\in F$, define a linear map
	\[
		\Phi_y:E^\vee\longrightarrow K,
		\qquad \Phi_y(\lambda)=r(\lambda)(y).
	\]
	Then, the map
	\[
		\Phi:F\longrightarrow\Hom_K(E^{\vee},K),
		\qquad y\longmapsto\Phi_y
	\]
	is well-defined. Moreover, since $r$ is $K$-linear, so is $\Phi$.
	Applying Step 2 to $E$, we obtain the bijective $K$-linear map $\eta_E^{-1}:\Hom_K(E^{\vee},K)\to E$. We set $s:=\eta_{E}^{-1}\Phi$.

	\smallskip
	\noindent\emph{Step 4: Continuity and the right-inverse identity.}
	For every $\lambda\in E^\vee$, it follows from the definition of $s$ that
	\[
		\Phi_y(\lambda)=\lambda (s(y))=r(\lambda)(y), \qquad (y\in F).
	\]
	Thus, $\lambda s=r(\lambda)\in F^{\vee}$.
	In particular, $\lambda s$ is continuous.
	By Step 1, each $U\in\mathcal U(E)$ can be written as
	$U=\bigcap_{i=1}^m\ker\lambda_i$ for suitable
	$\lambda_1,\ldots,\lambda_m\in E^\vee$.
	Therefore,
	\[
		s^{-1}(U)
		=\bigcap_{i=1}^m\ker(\lambda_i s)
		=\bigcap_{i=1}^m\ker r(\lambda_i)
	\]
	is open in $F$.
	Thus, $s$ is continuous at zero, and hence everywhere by linearity.

	Finally, for $y\in F$ and $\mu\in F^\vee$, we have
	\[
		\mu(t(s(y)))
		=(t^\vee(\mu))(s(y))
		=r(t^\vee(\mu))(y)
		=\mu(y).
	\]
	Since continuous linear forms separate the points of $F$ by Step 1, $t(s(y))=y$ for every $y\in F$, and hence $t\circ s=1_F$.
\end{proof}

The closedness of the image and the openness assertion are standard; see \cite[§10]{Kot69}. We include the proof for convenience of the reader.

\begin{lemma}\label{lem:closed-image}
	Let $t:D\to H$ be a continuous $K$-linear map between linearly
	compact $K$-vector spaces, and set $W=\Im(t)$. Then $W$ is closed and linearly
	compact.
	If $H/W$ is finite-dimensional, then $W$ is open in $H$.
\end{lemma}

\begin{proof}
	We first show that
	\[
		W=
		\{y\in H\mid \lambda(y)=0
		\text{ for every }\lambda\in\ker t^\vee\}.
	\]
	Indeed, if $y\in W$, then $y=t(x)$ for some $x\in D$. Hence, for
	every $\lambda\in\ker t^\vee$,
	\begin{equation}\label{eq:lambda}
		\lambda(y)=\lambda(t(x))=t^\vee(\lambda)(x)=0.
	\end{equation}
	Thus, $W$ is contained in the right-hand side.
	Conversely, consider $y\in H$, and assume that for every $\lambda\in\ker t^\vee$, $\lambda(y)=0$. For $\lambda_1,\lambda_2\in H^\vee$, if $t^\vee(\lambda_1)=t^\vee(\lambda_2)$, then $\lambda_1-\lambda_2\in\ker t^\vee$. In this case, $\lambda_1(y)=\lambda_2(y)$. Thus, we can define a $K$-linear form on $\Im(t^\vee)$ by
	\[
		t^\vee(\lambda)\longmapsto\lambda(y).
	\]
	Fix a subspace $C\subseteq D^\vee$ such that $D^\vee=\Im(t^\vee)\oplus C$.
	Extend the above $K$-linear form to a $K$-linear form
	$\Psi_y$ on $D^\vee$ by requiring
	$\Psi_y$ to vanish on $C$. It follows from the canonical evaluation
	isomorphism
	\[
		\eta_D:D\longrightarrow\Hom_K(D^\vee,K),
	\]
	that there exists $x\in D$ such that
	$\eta_D(x)=\Psi_y$.
	Therefore, for every $\lambda\in H^\vee$,
	\[
		\lambda(t(x))=t^\vee(\lambda)(x)=\Psi_y(t^\vee(\lambda))=\lambda(y).
	\]
	Since continuous $K$-linear forms on $H$ separate points, we conclude that $t(x)=y$.
	Hence, $y\in W$, and the claim follows.

	Consequently,
	\[
		W=\bigcap_{\lambda\in\ker t^\vee}\ker\lambda.
	\]
	Since every $\lambda\in H^\vee$ is continuous, each $\ker\lambda$
	is closed in $H$. Thus, $W$ is closed.

	Since $W$ is closed in the linearly compact space $H$,
	Lemma~\ref{lem:closed-subspace-linearly-compact} implies that
	$W$ is linearly compact.

	Finally, assume that $H/W$ is finite-dimensional. If
	$\lambda\in\ker t^\vee$, then by \eqref{eq:lambda}, it vanishes on  $W$, and thus factors uniquely
	through the quotient map
	\[
		H\longrightarrow H/W.
	\]
	This yields an injective $K$-linear map
	\[
		\ker t^\vee\hookrightarrow
		\Hom_K(H/W,K).
	\]
	Since $H/W$ is finite-dimensional, $\ker t^\vee$ is finite-dimensional.
	Let $\lambda_1,\ldots,\lambda_n$ be a basis of $\ker t^\vee$. By the characterization of $W$ above,
	\[
		W=\bigcap_{i=1}^n\ker\lambda_i.
	\]
	Each $\ker\lambda_i$ is open in $H$, since $\lambda_i$ is a
	continuous $K$-linear form. Hence, $W$ is open in $H$.
\end{proof}

\subsection{Minimal complexes}
We now turn to minimal complexes; see also
\cite[Proposition 4.3.18 and Corollary 4.3.19]{Kra22}.
Let $X$ be a bounded complex of finitely generated projective
$A$-modules, with differentials $d_X^i:X^i\to X^{i+1}$.
We call $X$ \emph{minimal} if
\[
	d_X^i(X^i)\subseteq JX^{i+1},
	\qquad\text{for every }i.
\]
A complex is \emph{contractible} if its identity map is chain
homotopic to zero, or equivalently, if it is isomorphic to zero in
$\Kcat$.

\begin{lemma}\label{lem:minimal}
	The following statements hold.
	\begin{itemize}
		\item[$(1)$] Every bounded complex of finitely generated projective $A$-modules
		      is chain isomorphic to the direct sum of a minimal complex and a
		      contractible complex.
		\item[$(2)$] A homotopy equivalence between minimal complexes is a chain isomorphism.
		\item[$(3)$] If $X$ is minimal, then $X_\ell$ is minimal for every
		      $\ell\ge2$. If also $X\ne0$, then $X_\ell$ is nonzero and
		      not contractible.
	\end{itemize}
\end{lemma}

\begin{proof}
	$(1)$ First assume that $X$ is not minimal.
	Decompose its terms into indecomposable projective modules.
	Since $X$ is not minimal, some differential $d_X^i$ has a component
	$u:U\to V$ between indecomposable projective modules such that
	$\Im(u)\nsubseteq JV$.
	Thus, the induced map $U/JU\to V/JV$ is nonzero.
	The tops of non-isomorphic indecomposable projective modules are non-isomorphic simple
	modules. Therefore, $U\simeq V$.
	Without loss of generality, we may assume that $U=V$. 
	Then the induced endomorphism of the simple top $U/JU$ is a multiplication by some $\lambda\in K\setminus\{0\}$.
	Hence,
	\[
		u=\lambda 1_U+\varepsilon,
		\qquad \varepsilon\in F^1\End_A(U).
	\]
	Since $u=\lambda(1_U+\lambda^{-1}\varepsilon)$, it is invertible
	by Lemma~\ref{lem:linear-compact}$(3)$.

	Write $X^i=U\oplus U'$ and $X^{i+1}=V\oplus V'$, so that
	\[
		d_X^i=\begin{pmatrix}u&b\\c&a\end{pmatrix}.
	\]
	The following matrix calculation separates the component $u$
	from the other components of $d_X^i$:
	\[
		\begin{pmatrix}1&0\\-cu^{-1}&1\end{pmatrix}
		\begin{pmatrix}u&b\\c&a\end{pmatrix}
		\begin{pmatrix}1&-u^{-1}b\\0&1\end{pmatrix}
		=\begin{pmatrix}u&0\\0&a-cu^{-1}b\end{pmatrix}.
	\]
	The two outside matrices are invertible.
	They implement changes of coordinates in degrees $i$ and $i+1$.
	Applying the same changes of coordinates to the neighboring differentials
	yields a complex chain-isomorphic to $X$.
	In this complex, the relation $d_X^i d_X^{i-1}=0$ implies that
	the component of $d_X^{i-1}$ into $U$, followed by $u$, is zero.
	Since $u$ is invertible, this component is zero.
	Similarly, the relation $d_X^{i+1}d_X^i=0$ implies that the component of
	$d_X^{i+1}$ out of $V$ is zero.
	Therefore
	\[
		\cdots\longrightarrow0\longrightarrow
		U\xrightarrow{u}V\longrightarrow0\longrightarrow\cdots
	\]
	is a direct summand of the new complex.
	It is contractible, with contracting homotopy $u^{-1}$
	from degree $i+1$ to degree $i$.
	Remove this summand and repeat if the remaining complex is not
	minimal.
	Each step removes two indecomposable projective summands from
	the terms of the complex.
	There are only finitely many such summands, so this process stops
	and leaves a minimal complex. The removed summands form a
	contractible complex.

	$(2)$ Let $f:X\to Y$ be a homotopy equivalence between minimal
	complexes, and let $g:Y\to X$ be a homotopy inverse.
	There are maps $h^i:X^i\to X^{i-1}$ such that
	\[
		(gf)^i-1_{X^i}
		=d_X^{i-1}h^i+h^{i+1}d_X^i.
	\]
	The first term on the right has image in $JX^i$ because $X$ is
	minimal.
	For the second term, minimality implies
	$d_X^i(X^i)\subseteq JX^{i+1}$, and it follows from $A$-linearity that
	$h^{i+1}(JX^{i+1})\subseteq JX^i$.
	Thus,
	\[
		(gf)^i-1_{X^i}\in F^1\End_A(X^i).
	\]
	The same argument implies
	$(fg)^i-1_{Y^i}\in F^1\End_A(Y^i)$.
	By Lemma~\ref{lem:linear-compact}$(3)$, both $(gf)^i$ and $(fg)^i$
	are invertible. Thus, $f^i$ has both a left inverse and a right
	inverse, as in the proof of Lemma~\ref{lem:linear-compact}$(4)$.
	Hence, each $f^i$ is invertible, and $f$ is a chain isomorphism.
	The same argument applies over $A_\ell$, whose radical is nilpotent.

	$(3)$ We have $\rad A_\ell=J/J^\ell$. If $X$ is minimal,
then each differential of $X_\ell$ has image in
$(\rad A_\ell)X_\ell^{i+1}$. Hence, $X_\ell$ is minimal.
Now assume that $X\ne0$. Consider an integer $i$ with
$X^i\ne0$. Since $X^i$ is finitely generated, Nakayama's
lemma implies that $X^i/JX^i\ne0$. Consequently, $X_\ell^i\ne0$, and hence
$X_\ell\ne0$.

Finally, assume that $X_\ell$ is contractible. Then
$X_\ell$ is homotopy equivalent to the zero complex.
Since both $X_\ell$ and the
zero complex are minimal, part $(2)$, applied over
$A_\ell$, implies that they are chain isomorphic.
This contradicts $X_\ell\ne0$.
\end{proof}

By Lemma~\ref{lem:minimal}$(1)$, every two-term complex is homotopy
equivalent to a minimal complex concentrated in degrees $-1$ and $0$.
Indeed, removing the contractible summands does not introduce
terms in other degrees.
The same is true for direct summands of two-term complexes in $\Kcat$.
Indeed, if $P\simeq X\oplus Y$ in $\Kcat$ and $P$ is two-term,
fix minimal representatives $P_{\min}$, $X_{\min}$ and $Y_{\min}$.
Then $P_{\min}$ and $X_{\min}\oplus Y_{\min}$ are homotopy
equivalent minimal complexes, so they are chain isomorphic by
Lemma~\ref{lem:minimal}$(2)$.
Since $P_{\min}$ has zero terms outside degrees $-1$ and $0$,
the same is true of both $X_{\min}$ and $Y_{\min}$.

\subsection{The presilting condition and truncation}
Let $P=(P^{-1}\xrightarrow{d}P^0)$ be a two-term complex in
$\Kcat$.
Set
\[
	E_A(P):=\End_A(P^{-1})\oplus\End_A(P^0),
	\qquad
	H_A(P):=\Hom_A(P^{-1},P^0).
\]
Equip these spaces with the filtrations induced by those on the Hom-spaces; explicitly,
\[
	F^rE_A(P):=F^r\End_A(P^{-1})\oplus F^r\End_A(P^0).
\]
Both spaces are complete, separated and linearly compact by
Lemma~\ref{lem:linear-compact}.
Define a $K$-linear map
\begin{equation}\label{eq:partial}
	\partial_d:E_A(P)\longrightarrow H_A(P),
	\qquad (a,b)\longmapsto bd-da.
\end{equation}
By \eqref{eq:filtration-product}, if $(a,b)\in F^rE_A(P)$, then
both $bd$ and $da$ belong to $F^rH_A(P)$.
Therefore,
\[
	\partial_d(F^rE_A(P))\subseteq F^rH_A(P),
	\qquad(r\ge0).
\]
Thus, $\partial_d$ is a continuous linear map between linearly
compact vector spaces.

The space of chain maps $P\to P[1]$ is naturally identified with $H_A(P)$,
and under this identification, the null-homotopic chain maps correspond exactly to $\Im(\partial_d)$.
Thus,
\begin{equation}\label{eq:coker}
	\coker\partial_d
	=H_A(P)/\Im(\partial_d)
	\simeq\Hom_{\Kcat}(P,P[1]).
\end{equation}
Thus, $P$ is presilting if and only if $\partial_d$ is surjective.

For a two-term complex
\[Q=(Q^{-1}\xlongrightarrow{d_Q}Q^0)\]
in $K^b(\proj B)$, where $B$ is a finite-dimensional $K$-algebra, the cokernel of the analogous map $\partial_{d_Q}$ is naturally isomorphic to the $E$-space $E(d_Q,d_Q)$ of the corresponding projective presentation in \cite[Definition~3.3]{DF15}. Thus, $Q$ is presilting if and only if the corresponding projective presentation is rigid.

We next examine the $\ell$-th truncations.
Set
\[
	P_\ell=(P^{-1}_\ell\xrightarrow{d_\ell}P^0_\ell),
	\qquad d_\ell:=A_\ell\otimes_A d,
\]
and
\[
E_\ell(P_\ell):=\End_{A_\ell}(P^{-1}_\ell)\oplus\End_{A_\ell}(P^0_\ell),\qquad
H_\ell(P_\ell):=\Hom_{A_\ell}(P^{-1}_\ell,P^0_\ell).
\]
The corresponding linear map is
\[
\partial_{d_\ell}:E_\ell(P_\ell)\longrightarrow H_\ell(P_\ell),
\qquad (a',b')\longmapsto b'd_\ell-d_\ell a'.
\]
By \eqref{eq:hom-truncation}, the truncation yields the canonical surjections
\[
	E_A(P)\longrightarrow E_\ell(P_\ell),
	\qquad H_A(P)\longrightarrow H_\ell(P_\ell),
\]
with kernels $F^\ell E_A(P)$ and $F^\ell H_A(P)$, respectively.
Since passage to the $\ell$-th truncation commutes with composition of maps, for every $(a,b)\in E_A(P)$, we have
\begin{equation}\label{eq:partial-truncation}
	\partial_d(a,b)_{\ell}
	=b_{\ell}\,d_\ell-d_\ell a_{\ell}
	=\partial_{d_\ell}(a_{\ell},b_{\ell}).
\end{equation}

\begin{lemma}\label{lem:truncation-presilting}
	Let $P$ be a two-term complex in $\Kcat$, and let $\ell\ge2$.
	Then $g(P_\ell)=g(P)$, where we identify $K_0(\proj A)$ and $K_0(\proj A_{\ell})$ using the indecomposable projective modules $Ae_i$ and $A_\ell e_i$.
	If $P$ is presilting, then $P_\ell$ is presilting as well.
\end{lemma}

\begin{proof}
	The canonical map
	\[
		K_0(\proj A)\longrightarrow K_0(\proj A_\ell),
		\qquad [Ae_i]\longmapsto[A_\ell e_i],
	\]
	is a bijection. Under this identification,
	\[
		g(P_\ell)=[P^0_\ell]-[P^{-1}_\ell]
		=[P^0]-[P^{-1}]=g(P).
	\]

	The second assertion also follows from \cite[Lemma~2.6(a)]{Kim24}.
	For a direct proof, assume that $P$ is presilting.
	We show that $\partial_{d_\ell}$ is surjective.
	Consider $h_\ell\in H_\ell(P_\ell)$.
	By \eqref{eq:hom-truncation}, $h_\ell$ can be lifted to some $h\in H_A(P)$.
	Since $\partial_d$ is surjective, there are
	$a\in\End_A(P^{-1})$ and $b\in\End_A(P^0)$ such that
	\[
		h=bd-da.
	\]
	Truncating this equality, we obtain
	\[
		h_\ell=b_\ell\,d_\ell-d_\ell a_\ell
		=\partial_{d_\ell}(a_\ell,b_\ell).
	\]
	Thus, $\partial_{d_\ell}$ is surjective.
	Therefore, it follows from \eqref{eq:coker} that
	$\Hom_{\Kl}(P_\ell,P_\ell[1])=0$.
	Hence, $P_\ell$ is presilting.
\end{proof}

\begin{proposition}\label{prop:self-extension-truncations}
	Let $P\in\Kcat$ be a two-term complex, and set
	\[
		\mathcal E_A(P):=\Hom_\Kcat(P,P[1]),
		\qquad
		\mathcal E_\ell(P_\ell):=\Hom_{\Kl}(P_\ell,P_\ell[1]).
	\]
	The following conditions are equivalent:
	\begin{enumerate}
		\item[$(i)$] $\dim_K\mathcal E_A(P)<\infty$;
		\item[$(ii)$] the sequence $\{\dim_K\mathcal E_\ell(P_\ell)\}_{\ell\geq 2}$ is bounded;
		\item[$(iii)$] the canonical maps
		      $\mathcal E_A(P)\to\mathcal E_\ell(P_\ell)$ are isomorphisms for all sufficiently large $\ell$.
	\end{enumerate}
\end{proposition}

\begin{proof}
	Let $H=H_A(P)$ and $W=\Im(\partial_d)$.
	By \eqref{eq:coker},
	\[
		\mathcal E_A(P)\simeq H/W.
	\]
	We first describe the corresponding quotient at each truncation level.
	By \eqref{eq:hom-truncation}, the truncation maps induce the canonical surjections
	\[
		E_A(P)\longrightarrow E_\ell(P_\ell),
		\qquad
		H_A(P)\longrightarrow H_\ell(P_\ell),
	\]
	with kernels $F^\ell E_A(P)$ and $F^\ell H_A(P)$, respectively.
	Moreover, \eqref{eq:partial-truncation} shows that truncation is compatible with $\partial_d$, that is,
	\[
		\partial_d(a,b)_\ell
		=\partial_{d_\ell}(a_\ell,b_\ell), \qquad (a,b)\in E_A(P).
	\]
	Consequently, using \eqref{eq:coker} over $A_\ell$, we obtain a canonical isomorphism
	\begin{equation}\label{eq:extension-quotient}
		\mathcal E_\ell(P_\ell)
		\simeq
		\frac{H/F^\ell H}{(W+F^\ell H)/F^\ell H}
		\simeq
		\frac{H}{W+F^\ell H}.
	\end{equation}
	Therefore, the canonical map
	$\mathcal E_A(P)\to\mathcal E_\ell(P_\ell)$
	makes the following diagram commutative:
	\[\begin{tikzcd}[cramped,sep=small]
			{\mathcal E_A(P)} && {\mathcal E_\ell(P_\ell)} \\
			\\
			{H/W} && {H/(W+F^\ell H)}
			\arrow[from=1-1, to=1-3]
			\arrow[from=1-1, to=3-1]
			\arrow[from=1-3, to=3-3]
			\arrow[from=3-1, to=3-3]
		\end{tikzcd}\]

	\smallskip
	\noindent\emph{$(i)\implies(iii)$.}
	Assume that $\dim_K\mathcal E_A(P)<\infty$. Then $H/W$ is
	finite-dimensional. Thus, since $\partial_d$ is a morphism between linearly compact vector spaces, it follows from
	Lemma~\ref{lem:closed-image} that $W$ is open. Hence, there exists $L\ge2$ such that
	\[
		F^L H\subseteq W.
	\]
	For every $\ell\ge L$, we then have
	\[
		W+F^\ell H=W,
	\]
	and therefore, \eqref{eq:extension-quotient} yields the canonical isomorphisms
	\[
		\mathcal E_\ell(P_\ell)\simeq H/W\simeq\mathcal E_A(P).
	\]

	\smallskip

	\noindent\emph{$(iii)\implies(ii)$.}
	For each $\ell\ge2$, the algebra $A_\ell$ is finite-dimensional, and hence
	$\mathcal E_\ell(P_\ell)$ is finite-dimensional.
	By $(iii)$, for all sufficiently large $\ell$,
	\[
		\mathcal E_A(P)\simeq\mathcal E_\ell(P_\ell).
	\]
	In particular, the dimensions
	$\dim_K\mathcal E_\ell(P_\ell)$ are eventually constant and finite. Since the
	finitely many remaining terms are finite-dimensional, the sequence
	$\{\dim_K\mathcal E_\ell(P_\ell)\}_{\ell\ge2}$ is bounded.

	\smallskip
	\noindent\emph{$(ii)\implies(i)$.}
	Assume that the integers $\dim_K\mathcal E_\ell(P_\ell)$ are bounded.
	For each $\ell\ge2$, set
	\[
		U_\ell=W+F^\ell H.
	\]
	By \eqref{eq:extension-quotient},
	\[
		\dim_K\mathcal E_\ell(P_\ell)
		=\codim_H U_\ell.
	\]
	The subspaces $U_\ell$ form a decreasing sequence:
	\[
		U_{\ell+1}\subseteq U_\ell.
	\]
	Consequently, their codimensions form an ascending sequence of
	nonnegative integers. By the boundedness assumption, this sequence stabilizes. Thus, there exists $L\ge2$ such that
	\[
		U_\ell=U_L
		\qquad(\ell\ge L).
	\]

	We claim that
	\[
		\bigcap_{\ell\ge2}U_\ell=W.
	\]
	The inclusion $W\subseteq\bigcap_{\ell\ge2}U_\ell$ is immediate.
	For the reverse inclusion, let $x\notin W$. Since $W$ is closed,
	there exists $r\ge2$ such that
	\[
		x+F^rH\subseteq H\setminus W.
	\]
	If $x$ belonged to $W+F^rH$, we could write $x=w+u$ with
	$w\in W$ and $u\in F^rH$, which would imply
	\[
		w=x-u\in x+F^rH\subseteq H\setminus W,
	\]
	a contradiction. Hence, $x\notin W+F^rH=U_r$. This proves the claim.

	Since $U_\ell=U_L$ for all $\ell\ge L$, we now obtain
	\[
		W
		=\bigcap_{\ell\ge2}U_\ell
		=U_L.
	\]
	Therefore,
	\[
		\dim_K(H/W)
		=\codim_H U_L
		<\infty.
	\]
	Now, using \eqref{eq:coker}, we conclude that
	\[
		\dim_K\mathcal E_A(P)<\infty.
	\]
\end{proof}

\begin{corollary}[Detection of presiltingness]\label{cor:detect-presilting}
	A two-term complex $P$ over $A$ is presilting if and only if $P_\ell$
	is presilting for every $\ell$ in an unbounded set of levels.
\end{corollary}
\begin{proof}
	If $P$ is presilting, then $\mathcal E_A(P)=0$. By
	Proposition~\ref{prop:self-extension-truncations}, there exists
	$L\geq 2$ such that
	\[
		\mathcal E_A(P)\simeq\mathcal E_\ell(P_\ell),
		\qquad(\ell\geq L).
	\]
	Hence, $\mathcal E_\ell(P_\ell)=0$ for all $\ell\geq L$. Thus,
	$P_\ell$ is presilting for every $\ell\geq L$.

	Conversely, assume that there is an unbounded set
	$S\subseteq\ZZ_{\ge2}$ such that $P_\ell$ is presilting
	for every $\ell\in S$. Then
	$\mathcal E_\ell(P_\ell)=0$ for every $\ell\in S$.
	By \eqref{eq:extension-quotient}, the sequence
	$\{\dim_K\mathcal E_\ell(P_\ell)\}_{\ell\geq2}$ is nondecreasing.
	Consequently, this sequence is identically zero, and in
	particular is bounded. Therefore, by
	Proposition~\ref{prop:self-extension-truncations},
	$\mathcal E_A(P)\simeq\mathcal E_\ell(P_\ell)=0$ for all
	sufficiently large $\ell$. Thus,
	$\mathcal E_A(P)=0$, and hence $P$ is presilting.
\end{proof}

\section{Finite determinacy}\label{sec:finite}

We first fix the two projective terms of a two-term complex with
finite-dimensional self-extension space and vary its differential.
A sufficiently small perturbation of the differential yields a complex chain-isomorphic to the original.
We use the spaces $E_A(P)$ and $H_A(P)$, their filtration, and the map $\partial_d$ from Section~\ref{sec:prelim}.

\begin{proposition}[Correction]\label{prop:differential}
	Let $P=(P^{-1}\xrightarrow{d}P^0)$ be a two-term complex with
	\[\dim_K\Hom_\Kcat(P,P[1])<\infty.\]
	Then there is an integer $N\ge2$ such that, for every $h\in F^NH_A(P)$,
	there are automorphisms
	\[
		\alpha\in1+F^1\End_A(P^{-1}),
		\qquad
		\beta\in1+F^1\End_A(P^0)
	\]
	satisfying
	\[
		\beta^{-1}(d+h)\alpha=d.
	\]
	In particular, the two-term complexes with differentials $d+h$
	and $d$ are chain isomorphic.
\end{proposition}

\begin{proof}
	Set
	$
		W=\Im\partial_d\subseteq H_A(P),
	$
	where
	$
		\partial_d:E_A(P)\to H_A(P)
	$
	is the map defined in \eqref{eq:partial}. By \eqref{eq:coker},
	$
		H_A(P)/W\simeq\Hom_\Kcat(P,P[1]),
	$
	so $H_A(P)/W$ is finite-dimensional. Since $\partial_d$ is a
	continuous $K$-linear map between linearly compact $K$-vector
	spaces, Lemmas~\ref{lem:closed-image} and \ref{lem:split} imply that $W$ is open in
	$H_A(P)$ and that the induced surjection
	$
		\partial_d:E_A(P)\to W
	$
	admits a continuous $K$-linear right inverse
	$
		\sigma:W\to E_A(P)
	$
	satisfying
	$
		\partial_d\circ\sigma=1_W.
	$

	\smallskip
	\noindent\emph{Step 1: Choice of the truncation level.}
	Since $W$ is open in $H_A(P)$, there exists an integer $N_1\ge2$
	such that
	\[
		F^{N_1}H_A(P)\subseteq W.
	\]
	On the other hand, since $\sigma$ is continuous at $0$ and
	$F^1E_A(P)$ is an open neighborhood of $0$, there exists an integer
	$N_2\ge N_1$ such that
	\[
		\sigma(F^{N_2}H_A(P))\subseteq F^1E_A(P).
	\]
	Set
	$
		N=N_2.
	$
	Then,
	\begin{equation}\label{eq:sigma-bound}
		F^NH_A(P)\subseteq W,
		\qquad
		\sigma(F^NH_A(P))\subseteq F^1E_A(P).
	\end{equation}
	We fix this $N$ for the remainder of the proof.

	\smallskip
	\noindent\emph{Step 2: Successive corrections.}
	Consider $h\in F^NH_A(P)$ and set $h_0=h$.
	We construct inductively elements
	\[
		h_r\in H_A(P), \qquad
		(a_r,b_r)\in E_A(P)
	\]
	such that
	\begin{equation}\label{eq:hr-filtration}
		h_r\in F^{N+r}H_A(P),
	\end{equation}
	and
	\begin{equation}\label{eq:ar-br-filtration}
		a_r\in F^1\End_A(P^{-1}),
		\qquad
		b_r\in F^1\End_A(P^0).
	\end{equation}
	Assume that $h_r$ is constructed and satisfies
	\eqref{eq:hr-filtration}. Since
	\[
		F^{N+r}H_A(P)\subseteq F^NH_A(P)\subseteq W,
	\]
	we may define
	\[
		(a_r,b_r):=\sigma(h_r).
	\]
	In this case, \eqref{eq:sigma-bound} implies \eqref{eq:ar-br-filtration}.
	Consequently, by Lemma~\ref{lem:linear-compact}$(3)$,
	\[
		1+a_r\in\Aut_A(P^{-1}),
		\qquad
		1+b_r\in\Aut_A(P^0).
	\]
	Since $\partial_d\circ\sigma=1_W$ and
	$\partial_d(a_r,b_r)=b_rd-da_r$, we have
	\[
		h_r=b_rd-da_r.
	\]
	Therefore,
	\begin{align*}
		(d+h_r)(1+a_r)
		 & =d+da_r+h_r+h_ra_r \\
		 & =(1+b_r)d+h_ra_r.
	\end{align*}
	Define $h_{r+1}:=(1+b_r)^{-1}h_ra_r$.
	Then,
	\begin{equation}\label{eq:correction}
		(1+b_r)^{-1}(d+h_r)(1+a_r)
		=d+h_{r+1}.
	\end{equation}
	Since $h_r\in F^{N+r}H_A(P)$ and
	$a_r\in F^1\End_A(P^{-1})$, it follows from
	\eqref{eq:filtration-product} that
	\[
		h_ra_r\in F^{N+r+1}H_A(P).
	\]
	Hence,
	$
		h_{r+1}\in F^{N+r+1}H_A(P).
	$
	This proves \eqref{eq:hr-filtration} for $r+1$, and also shows that
	\[h_{r+1}\in F^NH_A(P)\subseteq W.\]
	Thus, the construction continues for all $r\ge0$.
	Therefore,
	$
		h_r\to 0
	$
	in $H_A(P)$. Since $\sigma$ is continuous and linear,
	$
		(a_r,b_r)=\sigma(h_r)\to 0
	$
	in $E_A(P)$. In particular,
	$
		a_r\to 0
	$
	and
	$
		b_r\to 0
	$.

	\smallskip
	\noindent\emph{Step 3: Construction of the limiting automorphisms.}
	For $r\ge0$, define
	\[
		\alpha_r:=(1+a_0)\cdots(1+a_{r-1}),
		\qquad
		\beta_r:=(1+b_0)\cdots(1+b_{r-1}),
	\]
	with $\alpha_0=\beta_0=1$.
	We first prove that $\{\alpha_r\}_{r\geq 0}$ is a Cauchy sequence. For $t\ge1$, since $a_r\to0$, there exists $r_0$ such that
	\[
		a_r\in F^t\End_A(P^{-1}),
		\qquad(r\ge r_0).
	\]
	For $r\ge r_0$, it follows from \eqref{eq:filtration-product} that
	\[
		\alpha_{r+1}-\alpha_r
		=\alpha_ra_r
		\in F^t\End_A(P^{-1}).
	\]
	Hence, for $s>r\ge r_0$,
	\[
		\alpha_s-\alpha_r
		=\sum_{j=r}^{s-1}(\alpha_{j+1}-\alpha_j)
		\in F^t\End_A(P^{-1}).
	\]
	Thus, $\{\alpha_r\}_{r\geq 0}$ is Cauchy. Since
	$\End_A(P^{-1})$ is complete, there exists
	\[
		\alpha=\lim_{r\to\infty}\alpha_r
	\]
	in $\End_A(P^{-1})$.
	Applying a similar argument to the sequence $\{\beta_r\}_{r\geq 0}$, we obtain a limit
	\[
		\beta=\lim_{r\to\infty}\beta_r
	\]
	in $\End_A(P^0)$.

	Moreover, direct calculations establish that $\alpha_r\in 1+F^1\End_A(P^{-1})$ and $\beta_r\in 1+F^1\End_A(P^0)$, for any $r\geq 0$. Since $F^1\End_A(P^{-1})$ and $F^1\End_A(P^{0})$ are closed, the limits satisfy
	\[
		\alpha\in 1+F^1\End_A(P^{-1}),
		\qquad
		\beta\in 1+F^1\End_A(P^0).
	\]
	Therefore, $\alpha$ and $\beta$ are automorphisms by Lemma~\ref{lem:linear-compact}$(3)$.

	\smallskip
	\noindent\emph{Step 4: Passage to the limit.}
	We claim that
	\begin{equation}\label{eq:iterated-correction}
		\beta_r^{-1}(d+h)\alpha_r=d+h_r
		\qquad(r\ge0).
	\end{equation}
	For $r=0$, this is the identity $d+h=d+h_0$. Assume that
	\eqref{eq:iterated-correction} holds for some $r\geq 0$. Since
	\[
		\alpha_{r+1}=\alpha_r(1+a_r),
		\qquad
		\beta_{r+1}=\beta_r(1+b_r),
	\]
	we obtain
	\begin{align*}
		\beta_{r+1}^{-1}(d+h)\alpha_{r+1}
		 & =(1+b_r)^{-1}
		\beta_r^{-1}(d+h)\alpha_r(1+a_r) \\
		 & =(1+b_r)^{-1}(d+h_r)(1+a_r)   \\
		 & =d+h_{r+1},
	\end{align*}
	where the last equality follows from \eqref{eq:correction}.

	Since
	$h_r\in F^{N+r}H_A(P)$, it follows from \eqref{eq:filtration-product} that
	$
		\beta_rh_r\in F^{N+r}H_A(P)
	$.
	Consequently,
	$
		\beta_rh_r\to 0.
	$
	Moreover, \eqref{eq:filtration-product} implies that composition with the fixed map $d$ is continuous. Thus, using
	$\alpha_r\to\alpha$ and $\beta_r\to\beta$, we may pass to the limit in
	$
		(d+h)\alpha_r=\beta_rd+\beta_rh_r
	$
	to obtain
	$
		(d+h)\alpha=\beta d.
	$
	Therefore,
	$
		\beta^{-1}(d+h)\alpha=d
	$.
\end{proof}

Consider a two-term complex
\[
	P_\ell=(P^{-1}_\ell\xlongrightarrow{d_\ell}P^0_\ell)
\]
in $\Kl$.
The group
\[
	G_\ell(P_\ell):=\Aut_{A_\ell}(P^{-1}_\ell)\times\Aut_{A_\ell}(P^0_\ell)
\]
acts on $H_\ell(P_\ell)$ by
$ (\alpha,\beta)\cdot f=\beta f\alpha^{-1}$.
Thus, two differentials with the same projective terms define
isomorphic complexes if they lie in the same $G_\ell(P_\ell)$-orbit. 
Consider the stabilizer of $d_\ell$
\[G_\ell(P_\ell)_{d_\ell}=\{(\alpha,\beta)\in G_\ell(P_\ell)\mid \beta d_\ell=d_\ell\alpha\}.\]
Since $G_\ell(P_\ell)$ is a nonempty Zariski open subset of $E_\ell(P_\ell)$, it follows that $G_\ell(P_\ell)_{d_\ell}$ is a Zariski open subset of $\ker\partial_{d_\ell}$. Thus,
\[\begin{aligned}
	\Krdim (G_\ell(P_\ell)\cdot d_\ell)&=\Krdim G_\ell(P_\ell)-\Krdim G_\ell(P_\ell)_{d_\ell} \\
	&=\dim_K E_\ell(P_\ell)-\dim_K\ker(\partial_{d_\ell}),
\end{aligned}\]
where $\Krdim$ denotes the Krull dimension.
Therefore,
\begin{equation}\label{eq:orbit-codimension}
\begin{aligned}
\coKrdim_{H_\ell(P_\ell)}(G_\ell(P_\ell)\cdot d_\ell) &= \dim_KH_\ell(P_\ell)-\dim_KE_\ell(P_\ell)+\dim_K\ker\partial_{d_\ell} \\
&= \dim_K\coker\partial_{d_\ell}.
\end{aligned}
\end{equation}

We now prove Theorem~\ref{thm:finite-determinacy}.
For the forward implication, we use the preceding proposition.
Here the projective terms of $X$ need not be the same as those of $P$.
We first identify these terms and then apply
Proposition~\ref{prop:differential}.

\begin{proof}[Proof of Theorem~\ref{thm:finite-determinacy}]
	\emph{$(i)\implies(ii)$.}
	Fix a minimal representative
	\[
		P=(P^{-1}\xlongrightarrow{d}P^0).
	\]
	Let $N(P)\ge2$ be a bound obtained by
	Proposition~\ref{prop:differential} for $P$.
	Fix $\ell\ge N(P)$, and let $X$ be a two-term complex such that $X_\ell\simeq P_\ell$
	in $\Kl$.
	By Lemma~\ref{lem:minimal}$(1)$, we may replace $X$ with a
	minimal two-term representative
	\[
		X=(X^{-1}\xrightarrow{d_X}X^0).
	\]
	Since passage to a truncation sends chain homotopies to chain homotopies, the
	isomorphism $X_\ell\simeq P_\ell$ is preserved.
	By Lemma~\ref{lem:minimal}$(3)$, both $X_\ell$ and $P_\ell$ are
	minimal. Consider a homotopy equivalence from $X_\ell$ to $P_\ell$. Then by Lemma~\ref{lem:minimal}$(2)$, this is a
	chain isomorphism. Denote its components by
	\[u_\ell:X^{-1}_\ell\xrightarrow{\sim}P^{-1}_\ell,
		\qquad
		v_\ell:X^0_\ell\xrightarrow{\sim}P^0_\ell.
	\]
	By Lemma~\ref{lem:linear-compact}$(4)$, the maps $u_\ell$ and
	$v_\ell$ lift to isomorphisms
	\[
		u:X^{-1}\xrightarrow{\sim}P^{-1},
		\qquad
		v:X^0\xrightarrow{\sim}P^0.
	\]
	Set
	\[
		\widetilde d:=vd_Xu^{-1}:P^{-1}\longrightarrow P^0.
	\]
	Then $X$ is chain isomorphic to the complex with differential
	$\widetilde d$. Moreover,
	\[
		\widetilde d_\ell
		=
		v_\ell d_{X,\ell}u_\ell^{-1}
		=
		d_\ell.
	\]
	Thus, $\widetilde d-d$ induces the zero map on the $\ell$-th truncation, and hence,
	by \eqref{eq:hom-truncation},
	\[
		h:=\widetilde d-d\in F^\ell H_A(P)
		\subseteq F^{N(P)}H_A(P).
	\]
	Proposition~\ref{prop:differential} yields automorphisms
	\[
		\alpha\in1+F^1\End_A(P^{-1}),
		\qquad
		\beta\in1+F^1\End_A(P^0)
	\]
	satisfying
	\[
		\beta^{-1}\widetilde d\alpha=\beta^{-1}(d+h)\alpha=d.
	\]
	Therefore, the complexes with differentials $\widetilde d$ and $d$
	are chain isomorphic. Consequently, $X\simeq P$ in
	$\Kcat$.

	\smallskip
	\noindent\emph{$(ii)\implies(i)$.}
	Consider a minimal representative
	\[
		P=(P^{-1}\xlongrightarrow{d}P^0)
	\]
	and a determining level $N$ for $P$ as in $(ii)$. Fix $\ell\ge N$.
	For $h\in F^NH_A(P)$, consider the two-term complex
	\[
		P(h)=(P^{-1}\xrightarrow{d+h}P^0).
	\]
	Since $h\in F^NH_A(P)\subseteq F^1H_A(P)$, by definition the complex $P(h)$ is minimal, and
	$P(h)_N=P_N$.
	By $(ii)$, $P(h)\simeq P$.
	Furthermore, Lemma~\ref{lem:minimal}$(2)$ implies that this isomorphism is a chain
	isomorphism. After passing to the $\ell$-th truncation, we obtain
	\[
		d_\ell+h_\ell\in G_\ell(P_\ell)\cdot d_\ell.
	\]
	As $h$ ranges over $F^NH_A(P)$, the truncations $h_\ell$ range over
	$F^NH_A(P)/F^\ell H_A(P)$. Hence,
	\begin{equation}\label{eq:affine-orbit}
		d_\ell+\bigl(F^NH_A(P)/F^\ell H_A(P)\bigr)
		\subseteq G_\ell(P_\ell)\cdot d_\ell
		\subseteq H_\ell(P_\ell).
	\end{equation}

	Write $H=H_A(P)$ and let
	$\pi:H/F^\ell H\to H/F^NH$ be the reduction map. Denote by
	$\mathcal O_j$ the orbit of $d_j$ at level $j$.
	By \eqref{eq:affine-orbit}, we have
	$\pi^{-1}(d_N)\subseteq\mathcal O_\ell$.
	By Lemma~\ref{lem:linear-compact}$(1),(4)$, every change of bases
	at level $N$ lifts to one at level $\ell$. Translating the preceding
	inclusion by such lifts, we obtain
	\[
	    \pi^{-1}(\mathcal O_N)=\mathcal O_\ell.
	\]
	A linear splitting of $\pi$ identifies $\pi^{-1}(\mathcal O_N)$
	with $\mathcal O_N\times\ker\pi$. Consequently, the codimensions
	of the two orbits in their respective spaces of differentials
	are equal. By \eqref{eq:orbit-codimension} and \eqref{eq:coker},
	\[
	    \dim_K\mathcal E_\ell(P_\ell)
	    =\dim_K\mathcal E_N(P_N)
	    \leq\dim_K(H/F^NH)
	    \qquad(\ell\ge N).
	\]
	Hence, the dimensions of the self-extension spaces at all finite
	levels are bounded. Proposition~\ref{prop:self-extension-truncations}
	implies that $\dim_K\Hom_\Kcat(P,P[1])<\infty$ and that
	$\mathcal E_A(P)\simeq\mathcal E_\ell(P_\ell)$ for all sufficiently
	large $\ell$. By \eqref{eq:extension-quotient}, the canonical map
	$\mathcal E_A(P)\to\mathcal E_N(P_N)$ is surjective, and the preceding
	equality shows that the two spaces have the same finite dimension.
	Thus, this map is an isomorphism.
\end{proof}

\begin{example}[A family over regular local algebras]
\label{ex:regular-local}
Let
\[
    A=K[[x_1,\ldots,x_d]],
    \qquad
    \mathfrak m=(x_1,\ldots,x_d),
\]
where $d\ge1$. This is a completed basic algebra with one simple
module, obtained from the completed path algebra on $d$ loops by
imposing the commutativity relations. Its quiver is depicted below,
with the loop label indicating the $d$ distinct loops:
\begin{center}
\begin{tikzpicture}[baseline=(current bounding box.center)]
    \node[example vertex] (v) at (0,0) {$1$};
    \draw[example arrow] (v.north west)
        .. controls +(-0.65,1.0) and +(0.65,1.0) ..
        node[midway,above=2pt] {$x_1,\ldots,x_d$} (v.north east);
\end{tikzpicture}
\end{center}
For $s\ge1$ and $f_1,\ldots,f_s\in
\mathfrak m$, set $I=(f_1,\ldots,f_s)$ and consider the two-term
complex
\[
    P_{\mathbf f}
    =
    \left(A^s\xrightarrow{\delta}A\right),
    \qquad
    \delta=(f_1,\ldots,f_s).
\]
The linearized change-of-basis map is
\[
    \partial_\delta:
    \End_A(A^s)\oplus\End_A(A)\longrightarrow
    \Hom_A(A^s,A)\simeq A^s,
    \qquad
    (B,c)\longmapsto c\delta-\delta B.
\]
Since $B$ is arbitrary, the coordinates of $\delta B$ range
independently over $I$. Moreover, every coordinate of $c\delta$
belongs to $I$. Hence
\[
    \Im\partial_\delta=I^{\oplus s}
    \qquad\text{and}\qquad
    \Hom_{\Kcat}(P_{\mathbf f},P_{\mathbf f}[1])
    \simeq (A/I)^s.
\]
Consequently, $P_{\mathbf f}$ is finitely determined precisely
when $I$ is $\mathfrak m$-primary, or equivalently, when $A/I$
is finite-dimensional over $K$.

For example, if $s=d$ and $f_i=x_i$, then
\[
    \Hom_{\Kcat}(P_{\mathbf f},P_{\mathbf f}[1])
    \simeq K^d.
\]
Thus, the resulting complex is finitely determined but not
presilting. When $d=s=1$ and $f_1=x_1^m$ with $m\ge 1$, the calculation specializes to
\[
    \dim_K\Hom_{\Kcat}(P_{\mathbf f},P_{\mathbf f}[1])=m.
\]
The least determining level in this case is $m+1$. Indeed, after
lifting a chain isomorphism of minimal representatives at level $m+1$,
the new differential is of the form $x_1^m(1+x_1u)$ for some $u\in A$,
where the second factor is a unit. If $m\ge2$, the zero differential on
the same terms agrees with $x_1^m$ modulo $(x_1^m)$ but has cokernel $A$.
Thus, level $m$ does not suffice. If $m=1$, level $2$ is the first
level under consideration.
In contrast, if $d\ge2$ and $s=1$ with $f_1=x_1$, then
\[
    \Hom_{\Kcat}(P_{\mathbf f},P_{\mathbf f}[1])
    \simeq K[[x_2,\ldots,x_d]],
\]
which is infinite-dimensional. More explicitly, for every $N\ge2$,
the complex
\[
    X_N=(A\xrightarrow{x_1+x_2^N}A)
\]
has the same $N$-th truncation as $P_{\mathbf f}$, but is not
isomorphic to it: the elements $x_1$ and $x_1+x_2^N$ generate
distinct principal ideals of $A$. This directly illustrates the
failure of finite determinacy when the self-extension space is
infinite-dimensional.
\end{example}

We next show that, at sufficiently high truncations, indecomposable
two-term presilting complexes remain indecomposable and distinct
isomorphism classes remain distinct.

\begin{proposition}[Eventual preservation of summands]\label{prop:summands}
	Let $P_1,\ldots,P_r$ be pairwise non-isomorphic indecomposable two-term complexes in $\Kcat$ such that
	\[
		\dim_K\Hom_\Kcat(P_i,P_i[1])<\infty
		\qquad(1\le i\le r).
	\]
	Then, for all sufficiently large $\ell$, their truncations are indecomposable and pairwise non-isomorphic.
\end{proposition}

\begin{proof}
	First, let $P$ be an indecomposable two-term complex satisfying
	\[
		\dim_K\Hom_\Kcat(P,P[1])<\infty.
	\]
	Consider a minimal representative
	\[
		P=(P^{-1}\xlongrightarrow{d}P^0),
	\]
	and let $N(P)$ be the bound furnished by
	Theorem~\ref{thm:finite-determinacy}$(ii)$. Consider $\ell\ge N(P)$.
	Assume that $P_\ell$ is not indecomposable. Since $P_\ell \neq 0$ by Lemma~\ref{lem:minimal}(3), there exist nonzero $X', Y'\in \Kl$ such that
	$P_\ell\simeq X'\oplus Y'$ in
	$\Kl$.
	By the observation following Lemma \ref{lem:minimal}, $X'$ and $Y'$ may be represented by two-term complexes. Let
	\[
		X'=(R'\xlongrightarrow{d'}S').
	\]
	Then there exist projective $A$-modules $R$ and $S$ such that $R_\ell\simeq R'$ and
	$S_\ell\simeq S'$.
	By \eqref{eq:hom-truncation}, $d'$ lifts to a map
	\[
		d_X:R\longrightarrow S.
	\]
	Thus,
	\[
		X=(R\xlongrightarrow{d_X}S)
	\]
	is a two-term complex with $X_\ell\simeq X'$. Similarly, there is a
	two-term complex $Y$ with $Y_\ell\simeq Y'$.
	Hence,
	\[
		(X\oplus Y)_\ell
		\simeq X'\oplus Y'
		\simeq P_\ell.
	\]
	Therefore, Theorem~\ref{thm:finite-determinacy} implies that $X\oplus Y\simeq P$. Since $X'$ and $Y'$ are nonzero, so are $X$ and $Y$, contradicting the indecomposability of $P$. Thus, $P_\ell$ is indecomposable.

	Now set $N=\max\{N(P_1),\ldots,N(P_r)\}$.
	For every $\ell\ge N$, each $(P_i)_\ell$ is indecomposable. If $(P_i)_\ell\simeq(P_j)_\ell$,
	then it follows from Theorem~\ref{thm:finite-determinacy}
	that $P_i\simeq P_j$.
	Thus, $i=j$, and the truncations are pairwise non-isomorphic.
\end{proof}

We next show that a uniform determining level exists on
the additive closure of a fixed complex.

\begin{proposition}[Uniform finite determinacy]
\label{thm:additive-determinacy}
Let $T$ be a two-term complex in $\Kcat$ with
$\dim_K\Hom_{\Kcat}(T,T[1])<\infty$. There is an integer $N_T\ge2$
such that, for every $P\in\add T$, every two-term complex $X\in\Kcat$
and every $\ell\ge N_T$,
\[ X_\ell\simeq P_\ell\text{ in }\Kl \quad\Longrightarrow\quad X\simeq P\text{ in }\Kcat. \]
Here $\add T$ is the additive closure of $T$, consisting of the direct summands of finite direct sums of
copies of $T$. In particular, the same level suffices for all multiplicities
of the indecomposable summands of $T$.
\end{proposition}

\begin{proof}
Let $T_i=(T_i^{-1}\xrightarrow{d_i}T_i^0)$ be minimal two-term
representatives of the distinct indecomposable summands of $T$. For each ordered pair $(i,j)$, let
\[ D_{ij}=\Hom_A(T_i^{-1},T_j^{-1})\oplus\Hom_A(T_i^0,T_j^0), \qquad H_{ij}=\Hom_A(T_i^{-1},T_j^0), \]
with their usual filtrations. The boundary
$\partial_{ij}:D_{ij}\to H_{ij}$ sends $(a,b)$ to $bd_i-d_ja$.
As in \eqref{eq:coker}, its cokernel is
$\Hom_{\Kcat}(T_i,T_j[1])$, a direct summand of
$\Hom_{\Kcat}(T,T[1])$. Thus the image $W_{ij}$ has finite
codimension. By Lemmas~\ref{lem:closed-image} and~\ref{lem:split},
$W_{ij}$ is open and $\partial_{ij}$ admits a continuous linear
section $\sigma_{ij}:W_{ij}\to D_{ij}$. There are only finitely many
pairs; hence there exists an integer $N=N_T\ge2$ such that
\[ F^NH_{ij}\subseteq W_{ij},\qquad \sigma_{ij}(F^NH_{ij})\subseteq F^1D_{ij} \qquad\text{for every }i,j. \]

Now fix $P\in\add T$. By the Krull--Schmidt property it has a minimal
representative with differential $d=\bigoplus_i d_i^{\oplus m_i}$
for some $m_i\ge0$. In the block from $T_i^{\oplus m_i}$ to
$T_j^{\oplus m_j}$, the boundary $\partial_d$ acts entrywise by
$\partial_{ij}$. The entrywise application of $\sigma_{ij}$ defines a
continuous section of $\partial_d$ on its image, since each matrix
has finitely many entries. This section satisfies \eqref{eq:sigma-bound}
with this value of $N$ for every tuple $(m_i)$. The proof of
Proposition~\ref{prop:differential}, starting from that bound, therefore
removes every perturbation $h\in F^NH_A(P)$ by a change of basis.

Finally, let $\ell\ge N$ and suppose $X_\ell\simeq P_\ell$. Replace
$X$ by a minimal two-term representative. By Lemma~\ref{lem:minimal},
the isomorphism of the truncations is represented by a chain
isomorphism. Its components lift to isomorphisms over $A$ by
Lemma~\ref{lem:linear-compact}$(4)$. In these coordinates the
differential of $X$ differs from $d$ by an element of
$F^\ell H_A(P)\subseteq F^NH_A(P)$, so $X\simeq P$. If $P=0$,
the same conclusion follows directly from Lemma~\ref{lem:minimal}$(3)$.
\end{proof}

The following example distinguishes a determining level from a level
at which the self-extension space is recovered.

\begin{example}[Unbounded determining levels]
\label{ex:skew-jet-order}
Assume that $q\in K^\times$ has infinite multiplicative order. Let $B$ be the completed
path algebra of the quiver with two arrows $a,b:1\to2$, a loop $x$ at $1$ and a loop $y$ at $2$,
modulo the closed ideal generated by $xa-ay$ and $xb-qby$.
We multiply paths from left to right. Write $R=K[[t]]$ and $Q_i=Be_i$ for $i=1,2$.
A path from $1$ to $2$ contains exactly one of the arrows $a,b$. The defining relations imply
$x^iay^j=ay^{i+j}$ and $x^iby^j=q^iby^{i+j}$. For each $n\ge0$,
in path length $n+1$ the relations identify consecutive monomials
$x^iay^{n-i}$, and likewise $x^iby^{n-i}$, by nonzero scalars,
without mixing the two families. Thus each family contributes one
basis vector, and the classes $ay^n,by^n$ are linearly independent.
Thus $e_1Be_2=aR\oplus bR$, where $t$ acts on the right as $y$.
The diagonal corners are $K[[x]]$ and $K[[y]]$, and $e_2Be_1=0$.

Let $I_2$ be the identity matrix and $E_{ij}$ the $2\times2$ matrix units. For each integer $d\ge1$, let
\[
 D=\begin{pmatrix}q^d&0\\0&1\end{pmatrix},\qquad
 G_d(t)=D+t^dE_{12},\qquad
 P^{(d)}=\bigl(Q_1^{\oplus2}\xrightarrow{\,aI_2+bG_d(t)\,}Q_2^{\oplus2}\bigr).
\]
Write $\mathcal K_B=K^b(\proj B)$ and let $N_J(P)$ be the least level
satisfying Theorem~\ref{thm:finite-determinacy}$(ii)$ for $J=\rad B$.
We will show that $N_J(P^{(d)})=d+2$ and that
\[ \End_{\mathcal K_B}(P^{(d)})\simeq K[\varepsilon]/(\varepsilon^2), \qquad \dim_K\Hom_{\mathcal K_B}(P^{(d)},P^{(d)}[1])=2. \]

Write elements of the projectives as row vectors, so differentials act
by right multiplication. A differential on these terms has the form
$aF(t)+bG(t)$ with $F,G\in M:=\operatorname{Mat}_2(R)$. If $F$ is
invertible, right multiplication by $F^{-1}$ normalizes the pair to
$(I_2,GF^{-1})$. A change of bases preserving the first coefficient
acts on the second by
\[ G(t)\longmapsto U(qt)G(t)U(t)^{-1},\qquad U\in\GL_2(R), \]
where $\GL_2(R)$ denotes the group of invertible $2\times2$ matrices over $R$.
Indeed, $U(x)a=aU(y)$ and $U(x)b=bU(qy)$.
At $(I_2,G_d)$ the linearized action sends $(U,V)\in M^2$ to
$(U-V,U(qt)G_d-G_dV)$. With the row-vector convention, this map
is the negative of the boundary map in \eqref{eq:partial}.
Eliminating the first component identifies its
cokernel with the cokernel of the $K$-linear map
\[ L:M\longrightarrow M,\qquad L(U)=U(qt)G_d-G_dU(t). \]
By \eqref{eq:coker} this is the self-extension space of $P^{(d)}$.
Chain endomorphisms correspond to $\ker L$, and $e_2Be_1=0$ rules
out nonzero homotopies between them.

To compute $\ker L$, write $U=\left(\begin{smallmatrix}p&r\\s&w\end{smallmatrix}\right)$.
The lower-left entry of $L(U)=0$ implies $q^ds(qt)=s(t)$, so $s=0$.
The diagonal equations now force $p,w$ to be constant. The upper-right
entry yields
\[ r(qt)-q^d r(t)=(w-p)t^d. \]
Comparison in degree $d$ implies $w=p$, and comparison in every other
degree yields $r\in Kt^d$. Thus the chain endomorphisms form the
algebra $KI_2\oplus Kt^dE_{12}\simeq K[\varepsilon]/(\varepsilon^2)$. It is local, so $P^{(d)}$ is indecomposable.

For $n\ge0$, the degree-$n$ coefficient of $L(t^nX)$ is
\[ S_n(X)=q^nXD-DX,\qquad X\in\operatorname{Mat}_2(K). \]
On $E_{ij}$ this operator acts by $q^nD_{jj}-D_{ii}$, which is
nonzero for $n>d$. Solving successively for the coefficients therefore
makes $L$ bijective on $t^{d+1}M$. The kernel and cokernel of
$L:M\to M$ therefore identify with those of the induced endomorphism of the finite-dimensional
space $M/t^{d+1}M$. They have equal dimension, so $\dim_K\coker L=2$.

Finally, deleting $t^dE_{12}$ splits the complex into two nonzero
summands. The deleted entry $by^d$ has path length $d+1$, so the
split complex has the same $(d+1)$-st truncation. This proves
$N_J(P^{(d)})\ge d+2$. Conversely, suppose a two-term complex has
truncation isomorphic to $(P^{(d)})_{d+2}$ at level $d+2$. As in the
proof of Theorem~\ref{thm:finite-determinacy}, we may pass to a minimal
representative and lift the chain isomorphism on its terms. Its
differential then agrees with that of $P^{(d)}$ modulo $J^{d+2}$.
Since $ay^j$ and $by^j$ have length $j+1$, normalizing $F$ leaves a
second coefficient congruent to $G_d$ modulo $t^{d+1}M$. If the
first error occurs in degree $n>d$, the change $U=I_2+t^nX$ adds
$S_n(X)$ in that degree and leaves lower coefficients fixed.
Invertibility of $S_n$ removes the error. These changes converge
under composition in $\GL_2(R)$ and induce an isomorphism with $P^{(d)}$.
The same holds at every higher level by reduction to level $d+2$.

In fact the self-extension space is already detected at level $2$.
At level $\ell\ge2$ the endomorphism matrices $U,V$ are considered modulo
$t^\ell$. The paths $ay^j$ and $by^j$ have length $j+1$, so the two
arrow coefficients are considered modulo $t^{\ell-1}$. The terms of degree
$\ell-1$ in $U,V$ therefore contribute zero to both components of the
boundary. Eliminating the first component $U-V$ as above identifies
the self-extension space with the cokernel of $L$ on
$M/t^{\ell-1}M$. If $\ell\le d+1$, the term $t^dE_{12}$ vanishes and the
operator in each degree $0\le n<\ell-1$ is $S_n$. Only $S_0$ has a
kernel, the two-dimensional space of diagonal matrices. If
$\ell\ge d+2$, the same recursion as above makes $L$ bijective on
$t^{\ell-1}M$. At every $\ell\ge2$, the canonical map on
self-extensions is therefore a surjection between two-dimensional
spaces, hence an isomorphism. The stabilization in
Proposition~\ref{prop:self-extension-truncations} thus occurs at
level $2$, whereas $N_J(P^{(d)})=d+2$.
\end{example}

This example suggests testing all lifts of the truncated differential
in the determination of the least determining level.

\begin{corollary}\label{cor:smaller-level}
Let $P=(P^{-1}\xrightarrow{d}P^0)$ be minimal, let $M$ be a determining
level for $P$, and fix $2\le N\le M$. Then $N$ determines $P$ if and
only if every map $f:P^{-1}_M\to P^0_M$ reducing to $d_N$ satisfies
\[ \dim_K\coker\partial_f=\dim_K\coker\partial_{d_N}. \]
Here $\partial_f$ is the boundary map over $A_M$.
\end{corollary}

\begin{proof}
Let $\pi:H_M(P_M)\to H_N(P_N)$ be reduction and $\mathcal O_j$ the
orbit of $d_j$. As in the proof of Theorem~\ref{thm:finite-determinacy},
$Z=\pi^{-1}(\mathcal O_N)$ is isomorphic to $\mathcal O_N\times\ker\pi$,
and every orbit in $Z$ meets $\pi^{-1}(d_N)$. If $N$ determines $P$,
that proof establishes $Z=\mathcal O_M$, so \eqref{eq:orbit-codimension}
implies the equality.

Conversely, the equality and \eqref{eq:orbit-codimension} imply that
each orbit in $Z$ has dimension $\dim Z$. The group of changes of
bases at level $N$ is open in a vector space, hence irreducible.
Its orbit $\mathcal O_N$ and therefore $Z$ are irreducible as well.
Each orbit in $Z$ is locally closed \cite[Proposition~1.65(b)]{Mil17}.
Having full dimension, it is dense and open in $Z$. Two nonempty
open subsets of $Z$ intersect, so $Z$ consists of a single orbit.
Let $X$ satisfy $X_N\simeq P_N$. As in Theorem~\ref{thm:finite-determinacy},
we can identify the terms of a minimal representative of $X$ with
those of $P$ so that its differential reduces to $d_N$. At level $M$
the differential lies in $Z=\mathcal O_M$. Hence $X_M\simeq P_M$,
and the defining property of $M$ implies $X\simeq P$.
\end{proof}

\section{Presilting complexes and \texorpdfstring{$g$}{g}-vector cones}\label{sec:silt}

This section establishes two structural properties of two-term
presilting complexes over $A$. We first prove that completeness is
equivalent to siltingness. We then establish $g$-vector injectivity
and show that the associated cones form a unimodular simplicial fan.

\subsection{Complete presilting complexes}\label{sec:silt-complete}
The proof of the completeness criterion uses two standard facts
about finite-dimensional algebras.
First, every two-term presilting complex is a direct summand of a
two-term silting complex.
Second, a two-term presilting complex is silting if and only if its number
of isomorphism classes of indecomposable summands equals the number
of isomorphism classes of simple modules.
In particular, if $P$ is two-term silting and $P\oplus V$ is
two-term presilting, then $V\in\add P$. Here $\add P$ consists of the direct summands of finite direct sums of copies of $P$.
These finite-dimensional results are formulated in terms of rigid projective presentations in \cite[Section~5]{DF15}, under the standing assumption of characteristic zero. We use \cite[Proposition~3.3]{AIR14} for the two-term silting formulation over our field $K$.
We also use that the classes of the indecomposable summands of a basic
silting complex form a $\ZZ$-basis of the Grothendieck group;
see \cite[Theorem~2.27]{AI12}.

For an object $T$ in an additive category, a morphism $f:R\to U$ with $U\in\add T$ is called a
\emph{left $\add T$-approximation} if every morphism from $R$ to
an object of $\add T$ factors through $f$.
It is said to be \emph{left minimal} if every endomorphism $a:U\to U$
satisfying $af=f$ is an automorphism.
The following is a special case of \cite[Lemma~2.9]{Kim24};
see also \cite[Proposition~2.24 and Lemma~2.25]{AI12}.

\begin{lemma}[{\cite[Lemma~2.9]{Kim24}}]\label{lem:finite-triangle}
	Let $B$ be a finite-dimensional algebra and let
	$P\in K^b(\proj B)$ be two-term silting.
	For every $R\in\proj B$, regarded as a complex concentrated in
	degree zero, there is a triangle
	\[
		R\xlongrightarrow{f}U\xlongrightarrow{g}V\longrightarrow R[1]
	\]
	with $U,V\in\add P$, such that $f$ is a minimal left
	$\add P$-approximation and
	\[
		\add U\cap\add V=\{0\}.
	\]
\end{lemma}

We use this finite-dimensional result to construct the corresponding
triangle over $A$ in the following lemma.

\begin{lemma}[Projective triangles from a complete presilting complex]
\label{lem:projective-triangle}
Let $P\in\Kcat$ be a basic complete two-term presilting complex.
Then, for every $R\in\proj A$, regarded as a complex concentrated in
degree zero, there exist $U,V\in\add P$ and a triangle
\[
    R\longrightarrow U\longrightarrow V\longrightarrow R[1].
\]
\end{lemma}

\begin{proof}
Consider a decomposition
\[
    P=P_1\oplus\cdots\oplus P_n,
\]
where the $P_i$ are pairwise non-isomorphic and indecomposable.
For $1\leq i\leq n$, fix a minimal two-term representative of $P_i$.

\smallskip
\noindent\emph{Step 1: The $g$-vectors form a $\ZZ$-basis.}
By Proposition~\ref{prop:summands} and
Lemma~\ref{lem:truncation-presilting}, there exists an integer $L\ge2$
such that for every $\ell\ge L$, $P_\ell$ is a basic two-term presilting
complex with $n$ indecomposable summands.
Since $A_\ell$ has exactly $n$ simple modules,
\cite[Proposition~3.3(b)]{AIR14} implies that $P_\ell$ is silting.
Hence, by \cite[Theorem~2.27]{AI12}, the vectors
$g((P_1)_\ell),\ldots,g((P_n)_\ell)$ form a
$\ZZ$-basis of $K_0(\proj A_\ell)=\ZZ^{\quiver_0}$.
Therefore, Lemma~\ref{lem:truncation-presilting} implies that the
$g$-vectors $g(P_1),\ldots,g(P_n)$ also form a $\ZZ$-basis.
Thus, the matrix
\[
    G=\begin{pmatrix}g(P_1)&\cdots&g(P_n)\end{pmatrix}
\]
belongs to $\GL_n(\ZZ)$.

\smallskip
\noindent\emph{Step 2: Constructing the objects $U$ and $V$ over $A$.}
Fix $R\in\proj A$, regarded as a complex concentrated in degree
zero. Using the basis $\{[Ae_i]\}_{i\in\quiver_0}$ of $K_0(\proj A)$,
consider $[R]$ as an integer column vector. Set
\[
    c=G^{-1}[R]\in\ZZ^n,\qquad
    c_i^+=\max\{c_i,0\},\qquad
    c_i^-=\max\{-c_i,0\}.
\]
Define two-term complexes over $A$ by
\[
    U=\bigoplus_{i=1}^nP_i^{\oplus c_i^+},
    \qquad
    V=\bigoplus_{i=1}^nP_i^{\oplus c_i^-}.
\]
Then $U,V\in\add P$, and hence $U$ and $V$ are two-term presilting.

\smallskip
\noindent\emph{Step 3: Constructing a triangle over $A_\ell$.}
Let $N(V)$ be as in Theorem~\ref{thm:finite-determinacy}$(ii)$, and
fix $\ell\ge\max\{L,N(V)\}$.
The module $R_\ell$ is projective over $A_\ell$. Applying
Lemma~\ref{lem:finite-triangle} to the silting complex $P_\ell$ and the projective module $R_\ell$, we obtain a triangle
\[
    R_\ell\xlongrightarrow{\widetilde f}\widetilde U
    \xlongrightarrow{\widetilde g}\widetilde V
    \xlongrightarrow{\widetilde h}R_\ell[1]
\]
with $\widetilde U,\widetilde V\in\add P_\ell$ and
$\add\widetilde U\cap\add\widetilde V=\{0\}$.
Since $P_\ell$ is basic, there exist uniquely determined nonnegative
integers $a_i,b_i$ such that
\[
    \widetilde U\simeq
    \bigoplus_{i=1}^n(P_i)_\ell^{\oplus a_i},
    \qquad
    \widetilde V\simeq
    \bigoplus_{i=1}^n(P_i)_\ell^{\oplus b_i}.
\]
The triangle yields
\[
    [\widetilde U]-[\widetilde V]=[R_\ell]
\]
in $K_0(\proj A_\ell)$. Under the vertex-basis identification
$K_0(\proj A_\ell)\simeq\ZZ^{\quiver_0}$, using
$g((P_i)_\ell)=g(P_i)$ and $[R_\ell]=[R]$, it follows that
\[
    G(a-b)=[R].
\]
By the definition of $c$, we therefore have $a-b=c$.
The condition $\add\widetilde U\cap\add\widetilde V=\{0\}$
implies that, for every $i$, at least one of $a_i,b_i$ is zero.
Consequently,
\[
    a_i=c_i^+,\qquad b_i=c_i^-
    \qquad(1\le i\le n).
\]
Hence, $\widetilde U\simeq U_\ell$ and
$\widetilde V\simeq V_\ell$. After replacing the two objects in the
triangle by these isomorphic objects, we obtain a triangle
\begin{equation}\label{eq:truncated-triangle}
    R_\ell\xlongrightarrow{f_\ell}U_\ell
    \xlongrightarrow{g_\ell}V_\ell\longrightarrow R_\ell[1]
\end{equation}
in $\Kl$.

\smallskip
\noindent\emph{Step 4: Lifting the first map and identifying its cone.}
Represent $f_\ell$ by a chain map. Since $R_\ell$ is concentrated in
degree zero and $U_\ell$ is two-term, this chain map is determined by
a map
\[
    f_\ell^0:R_\ell\longrightarrow U^0_\ell.
\]
It follows from \eqref{eq:hom-truncation} that there exists an
$A$-linear map
\[
    f^0:R\longrightarrow U^0
\]
whose truncation is $f_\ell^0$. Since $R$ is concentrated in degree
zero, $f^0$ defines a chain map $f:R\to U$. Let
\[
    C=\Cone(f)
    =
    \left(
    U^{-1}\oplus R
    \xrightarrow{\,(d_U\ \ f^0)\,}
    U^0
    \right).
\]
Then $C$ is a two-term complex and, by construction,
$C_\ell=\Cone(f_\ell)$. The triangle
\eqref{eq:truncated-triangle} therefore implies
$C_\ell\simeq V_\ell$ in $\Kl$.
Since $\ell\ge N(V)$, Theorem~\ref{thm:finite-determinacy}$(ii)$
implies that $C\simeq V$ in $\Kcat$.
Thus, the triangle
\[
    R\longrightarrow U\longrightarrow C\longrightarrow R[1]
\]
has $U\in\add P$ and $C\simeq V\in\add P$, as required.
\end{proof}

The projective-triangle lemma supplies the generation criterion
needed for the converse. We can now prove
Theorem~\ref{thm:complete-silting}.

\begin{proof}[Proof of Theorem~\ref{thm:complete-silting}]
    Every silting complex has exactly $n=|\quiver_0|$ isomorphism classes of
    indecomposable summands by \cite[Theorem~2.27]{AI12}.
    For the converse, let $P\in\Kcat$ be complete two-term presilting.
    We may assume that $P$ is basic.
    By Lemma~\ref{lem:projective-triangle}, for every
    $R\in\proj A$ there are $U,V\in\add P$ and a triangle
    \[
        R\longrightarrow U\longrightarrow V\longrightarrow R[1].
    \]
    Since $U\in\add P\subseteq\thick(P)$ and
    $V\in\add P\subseteq\thick(P)$, it follows that
    $R\in\thick(P)$. Thus, $A\in\thick(P)$.
    Therefore, since $\thick(A)=\Kcat$, it follows that
    $\thick(P)=\Kcat$.
\end{proof}

\subsection{Injectivity and the \texorpdfstring{$g$}{g}-vector fan}\label{sec:g}
To prove $g$-vector injectivity over $A$, we first recall the
finite-dimensional theorem, which is the two-term presilting version
of \cite[Theorem~5.5]{AIR14}. We then use finite determinacy to
transfer this result to $A$ and use the resulting injectivity to
establish the fan theorem.

\begin{theorem}[{\cite[Theorem~5.5]{AIR14}}]\label{thm:finite-g-injective}
	Let $B$ be a finite-dimensional basic $K$-algebra.
	If $P,Q\in K^b(\proj B)$ are two-term presilting complexes with
	$g(P)=g(Q)$, then $P\simeq Q$.
\end{theorem}

Applying this result to the truncations and invoking
Theorem~\ref{thm:finite-determinacy} establishes the corresponding
injectivity statement over $A$.

\begin{proof}[Proof of Theorem~\ref{thm:g-injective}]
	Let $P,Q\in\Kcat$ be two-term presilting complexes with
	$g(P)=g(Q)$.
	Fix $\ell\ge N(P)$, where $N(P)$ is the bound in
	Theorem~\ref{thm:finite-determinacy}$(ii)$.
	By Lemma~\ref{lem:truncation-presilting}, the truncations $P_\ell$
	and $Q_\ell$ are two-term presilting and satisfy
	\[
		g(P_\ell)=g(P)=g(Q)=g(Q_\ell),
	\]
	where we identify the Grothendieck groups using the vertex bases.
	Since $A_\ell$ is finite-dimensional and basic,
	Theorem~\ref{thm:finite-g-injective} implies that in $\Kl$, $Q_\ell\simeq P_\ell$.
	Therefore, it follows from Theorem \ref{thm:finite-determinacy} that $Q\simeq P$ in $\Kcat$.
\end{proof}

For a two-term presilting complex
$P=P_1\oplus\cdots\oplus P_s$ with each $P_i$ indecomposable, set
\[
	C(P):=\sum_{i=1}^s\RR_{\ge0}g(P_i)
	\subseteq\RR^{\quiver_0},
	\qquad C(0)=\{0\}.
\]
We now prove the fan theorem. The argument first establishes that
the generators of each cone extend to an integral basis and then
identifies the intersection of any two cones.

\begin{proof}[Proof of Theorem~\ref{thm:gfan}]
	\emph{Step 1: Unimodularity.}
	Let $P=P_1\oplus\cdots\oplus P_s$ be a basic two-term
	presilting complex, with each $P_i$ indecomposable.
	By Proposition~\ref{prop:summands} and
	Lemma~\ref{lem:truncation-presilting}, for all sufficiently
	large $\ell$, the complex
	\[
		P_\ell=(P_1)_\ell\oplus\cdots\oplus(P_s)_\ell
	\]
	is basic two-term presilting.
	By \cite[Proposition~3.3(a)]{AIR14} (see also \cite[Section~5]{DF15}),
	$P_\ell$ is a direct summand of a basic two-term silting complex.
	Hence, \cite[Theorem~2.27]{AI12} shows that
	$g((P_1)_\ell),\ldots,g((P_s)_\ell)$ extend to a
	$\ZZ$-basis of $\ZZ^{\quiver_0}$.
	Since $g((P_i)_\ell)=g(P_i)$ for every $i$, the same holds for
	$g(P_1),\ldots,g(P_s)$.
	Thus, $C(P)$ is a unimodular simplicial cone of dimension $s$.

	\smallskip
	\noindent\emph{Step 2: Intersections of cones.}
	Let $Q=Q_1\oplus\cdots\oplus Q_r$ be another basic two-term
	presilting complex, and let $W$ be the maximal common direct
	summand of $P$ and $Q$. If
	$v\in C(P)\cap C(Q)\cap\ZZ^{\quiver_0}$, Step~1 yields expressions
	\[
		v=\sum_i a_i g(P_i)=\sum_j b_j g(Q_j),
		\qquad a_i,b_j\in\ZZ_{\ge0}.
	\]
	It follows from Theorem~\ref{thm:g-injective} that $\bigoplus_iP_i^{\oplus a_i}\simeq\bigoplus_jQ_j^{\oplus b_j}$. By the Krull--Schmidt property, every
	summand occurring with positive multiplicity belongs to $\add W$.
	Hence, $v\in C(W)$. The intersection $C(P)\cap C(Q)$ is a
	rational polyhedral cone, so it is generated by its integral
	points. It follows that $C(P)\cap C(Q)\subseteq C(W)$.
	The reverse inclusion is immediate.

	\smallskip
	\noindent\emph{Step 3: The fan property.}
	Let $P=\bigoplus_{i=1}^s P_i$ be a basic two-term presilting complex. By Step~1, the vectors $g(P_1),\ldots,g(P_s)$ are linearly independent and extend to a $\ZZ$-basis of $\ZZ^{\quiver_0}$.
	Consequently, the faces of $C(P)$ are precisely the cones
	\[
		C(P_I)=\sum_{i\in I}\RR_{\ge0}g(P_i),
		\qquad
		P_I:=\bigoplus_{i\in I}P_i,
	\]
	where $I$ ranges over the subsets of $\{1,\ldots,s\}$.
	Since each $P_I$ is again a basic two-term presilting complex, the collection of cones is closed under passage to faces.

	Now, let $P$ and $Q$ be any two basic two-term presilting complexes,
	and let $W$ be their maximal common direct summand. By Step~2,
	\[
		C(P)\cap C(Q)=C(W).
	\]
	Since $W$ is a direct summand of both $P$ and $Q$, the preceding argument shows that $C(W)$ is a face of both $C(P)$ and $C(Q)$.
	Thus, the intersection of any two cones in the collection is a face of each. Together with the unimodularity established in Step~1, this proves that the cones $C(P)$ form a unimodular simplicial fan in $\RR^{\quiver_0}$.
\end{proof}

\section{Recovery from truncations}\label{sec:recovery}

The $g$-vector injectivity established in the preceding section
shows that a two-term presilting complex over $A$ is determined
by its $g$-vector. We now characterize the $g$-vectors realized
over $A$ in terms of those realized over its finite-dimensional
radical truncations. The key step is to lift compatible finite-level
complexes; we then use the resulting description to recover the
associated cones and characterize the points recovered in their supports.

\subsection{Recovery of presilting classes}

We first recover the set of presilting $g$-vectors. The key
observation is that the $g$-vector of a minimal presilting complex
determines its two projective terms. We establish this in the first
lemma and then prove a lifting result for compatible finite-level
complexes with these fixed terms.

For $\alpha\in\ZZ_{\geq 0}^{\quiver_0}$, define
\[
P(\alpha)=\bigoplus_{i\in\quiver_0}(Ae_i)^{\oplus\alpha_i},
\]
and for $\delta\in\ZZ^{\quiver_0}$, write
\[
\delta=\delta_+-\delta_-
\]
where $\delta_+,\delta_-\in\ZZ_{\geq 0}^{\quiver_0}$ are the coordinatewise
positive and negative parts of $\delta$. Set
\[
\norm{\delta}:=\sum_{i\in\quiver_0}|\delta_i|.
\]

\begin{lemma}[Terms of a presilting complex]\label{lem:truncated-terms}
    Let $P=(P^{-1}\xrightarrow{d} P^0)$ be a minimal two-term presilting complex over
    $A$. Then $P^{-1}$ and $P^0$ have no common
    indecomposable projective direct summand.
\end{lemma}

\begin{proof}
    Since $P$ is presilting, \eqref{eq:coker} shows that every map
    $P^{-1}\to P^0$ has the form $bd-da$. Minimality implies
    $d(P^{-1})\subseteq JP^0$, and hence each such map has image in $JP^0$.
    If the two terms had a common indecomposable summand $R$, the projection
    $P^{-1}\to R$ followed by the inclusion $R\to P^0$ would induce a
    nonzero map on tops, a contradiction.
\end{proof}

In particular, if a minimal two-term presilting complex has
$g$-vector $\delta$, then its terms are isomorphic to
$P(\delta_-)$ and $P(\delta_+)$, respectively. Thus, its
$g$-vector fixes the projective terms, and it remains to lift
the differential.

For $2\le\ell\le\ell'$, the canonical quotient homomorphism
$A_{\ell'}\to A_\ell$ induces a functor
\[
    \rho_{\ell,\ell'}:\Kcat_{\ell'}\longrightarrow\Kl,
    \qquad
    Y\longmapsto A_\ell\otimes_{A_{\ell'}}Y,
\]
which acts on morphisms represented by chain maps $f$ as
$\rho_{\ell,\ell'}(f)=1\otimes f$. We call these functors
the \emph{transition functors} between the truncations. They satisfy
\[
    \rho_{\ell,\ell}=\operatorname{id}_{\Kl},
    \qquad
    \rho_{\ell,\ell'}\circ\rho_{\ell',\ell''}
    \simeq\rho_{\ell,\ell''}
    \quad(2\le\ell\le\ell'\le\ell''),
\]
where the isomorphism is the canonical one induced by
associativity of tensor products.

\begin{lemma}[Lifting compatible two-term complexes]
\label{lem:fixed-term-lifting}
	Let $P^{-1},P^0\in\proj A$, and let
	$\mathcal S\subseteq\ZZ_{\ge2}$ be unbounded. For every
	$\ell\in\mathcal S$, let
	\[
		P^{(\ell)}
		=
		\left(
			P^{-1}_\ell
			\xrightarrow{d^{(\ell)}}
			P^0_\ell
		\right)
	\]
	be a two-term complex over $A_\ell$. Assume that
	\[
		\rho_{\ell,\ell'}P^{(\ell')}\simeq P^{(\ell)}
		\qquad\text{in }\Kl
	\]
	for all $\ell,\ell'\in\mathcal S$ with $\ell\le\ell'$.
	Then there exists a two-term complex
	\[
		P=(P^{-1}\xrightarrow{d}P^0)
	\]
	over $A$ such that
	\[
		P_\ell\simeq P^{(\ell)}
		\qquad\text{in }\Kl
		\quad\text{for every }\ell\in\mathcal S.
	\]
	If, in addition, every $P^{(\ell)}$ is presilting, then
	$P$ is presilting.
\end{lemma}

\begin{proof}
We first reduce to the case in which all the finite-level complexes
are minimal, while keeping track of the contractible summands so
that the resulting lift has the prescribed projective terms.

For each $\ell\in\mathcal S$, Lemma~\ref{lem:minimal}(1) ensures the
existence of a decomposition
\[
    P^{(\ell)}
    \simeq
    M^{(\ell)}\oplus
    \bigl(R^{(\ell)}\xrightarrow{\sim}R^{(\ell)}\bigr),
\]
where $M^{(\ell)}$ is a minimal two-term complex and the second
summand is contractible. Since truncation preserves minimality
and contractibility, the compatibility hypothesis implies that
\[
    \rho_{\ell,\ell'}M^{(\ell')}\simeq M^{(\ell)}
    \qquad(\ell\le\ell',\ \ell,\ell'\in\mathcal S).
\]
Both sides are minimal, so
Lemma~\ref{lem:minimal}(2) shows that this isomorphism is
represented by a chain isomorphism. In particular, the
multiplicities of the indecomposable projectives in each of the
terms of $M^{(\ell)}$ are independent of $\ell$.

The terms of $P^{(\ell)}$ are the fixed modules
$P^{-1}_\ell$ and $P^0_\ell$. It follows from the above
decomposition that the multiplicities in $R^{(\ell)}$ are
also independent of $\ell$. Thus, there exist projectives
$Q^{-1},Q^0,R\in\proj A$ such that, for every
$\ell\in\mathcal S$,
\[
    M^{(\ell),-1}\simeq Q^{-1}_\ell,\qquad
    M^{(\ell),0}\simeq Q^0_\ell,\qquad
    R^{(\ell)}\simeq R_\ell,
\]
and
\[
    P^{-1}\simeq Q^{-1}\oplus R,\qquad
    P^0\simeq Q^0\oplus R.
\]
Fix these identifications. We may therefore regard each minimal
complex $M^{(\ell)}$ as a complex
\[
    M^{(\ell)}
    =
    \left(Q^{-1}_\ell
    \xrightarrow{d^{(\ell)}}Q^0_\ell\right).
\]

We now construct a strictly compatible family of differentials
on these fixed minimal projective terms. Enumerate $\mathcal S$
in increasing order as
\[
    \mathcal S=\{\ell_1<\ell_2<\cdots\}.
\]
We construct minimal two-term complexes
\[
    \widetilde M^{(\ell_k)}
    =
    \left(Q^{-1}_{\ell_k}
    \xrightarrow{\widetilde d^{(\ell_k)}}Q^0_{\ell_k}\right)
\]
such that $\widetilde M^{(\ell_k)}\simeq M^{(\ell_k)}$
in $\Kcat_{\ell_k}$ and
\[
    \rho_{\ell_k,\ell_{k+1}}
    \widetilde M^{(\ell_{k+1})}
    =
    \widetilde M^{(\ell_k)}.
    \tag{$*$}
\]
For $k=1$, set
$\widetilde M^{(\ell_1)}=M^{(\ell_1)}$.
Assume that $\widetilde M^{(\ell_k)}$ has been constructed.
The compatibility hypothesis implies the existence of a homotopy equivalence
\[
    \rho_{\ell_k,\ell_{k+1}}M^{(\ell_{k+1})}
    \simeq \widetilde M^{(\ell_k)}.
\]
Both complexes are minimal, so this equivalence is represented
by a chain isomorphism. Denote its components by
\[
    u_k:Q^{-1}_{\ell_k}\xrightarrow{\sim}Q^{-1}_{\ell_k},
    \qquad
    v_k:Q^0_{\ell_k}\xrightarrow{\sim}Q^0_{\ell_k}.
\]
The chain-map identity yields
\[
    v_k\,\rho_{\ell_k,\ell_{k+1}}
    (d^{(\ell_{k+1})})
    =
    \widetilde d^{(\ell_k)}u_k.
    \tag{$**$}
\]

By Lemma~\ref{lem:linear-compact}(1), the maps $u_k$ and
$v_k$ lift to $A$-linear endomorphisms
\[
    u:Q^{-1}\to Q^{-1},
    \qquad
    v:Q^0\to Q^0.
\]
Since their truncations at level $\ell_k$ are isomorphisms,
Lemma~\ref{lem:linear-compact}(4) implies that $u$ and $v$
are automorphisms. Denote their truncations at level
$\ell_{k+1}$ by $u_{k+1}$ and $v_{k+1}$, respectively, and set
\[
    \widetilde d^{(\ell_{k+1})}
    =
    v_{k+1}d^{(\ell_{k+1})}u_{k+1}^{-1}.
\]
This is the differential of a complex chain-isomorphic to
$M^{(\ell_{k+1})}$. Truncating this equality to level
$\ell_k$ and using $(**)$, we obtain
\[
    \begin{aligned}
    \rho_{\ell_k,\ell_{k+1}}
    (\widetilde d^{(\ell_{k+1})})
    &=
    v_k\,\rho_{\ell_k,\ell_{k+1}}
    (d^{(\ell_{k+1})})\,u_k^{-1}\\
    &=\widetilde d^{(\ell_k)}.
    \end{aligned}
\]
This completes the induction.

Since $\mathcal S$ is unbounded, it is cofinal in
$\ZZ_{\ge2}$. Lemma~\ref{lem:linear-compact}(1) therefore
yields an isomorphism
\[
    \Hom_A(Q^{-1},Q^0)
    \xrightarrow{\ \sim\ }
    \varprojlim_{\ell\in\mathcal S}
    \Hom_{A_\ell}(Q^{-1}_\ell,Q^0_\ell).
\]
The compatible family
$(\widetilde d^{(\ell)})_{\ell\in\mathcal S}$
determines a unique map $d:Q^{-1}\to Q^0$ whose truncation
at every $\ell\in\mathcal S$ is
$\widetilde d^{(\ell)}$. Define
\[
    M=(Q^{-1}\xrightarrow{d}Q^0).
\]
By construction, $M_\ell\simeq M^{(\ell)}$ in
$\Kl$ for every $\ell\in\mathcal S$.

Finally, using the fixed decompositions
$P^{-1}\simeq Q^{-1}\oplus R$ and
$P^0\simeq Q^0\oplus R$, define
\[
    P=
    \left(
    Q^{-1}\oplus R
    \xrightarrow{\ d\oplus 1_R\ }
    Q^0\oplus R
    \right).
\]
The summand $(R\xrightarrow{1_R}R)$ is contractible.
Consequently, for every $\ell\in\mathcal S$,
\[
    P_\ell\simeq M_\ell\simeq M^{(\ell)}
    \simeq P^{(\ell)}
    \qquad\text{in }\Kl,
\]
as required.

If every $P^{(\ell)}$ is presilting, then so is every
$M^{(\ell)}$, since the two are isomorphic in the homotopy
category. Hence, $M_\ell$ is presilting for every
$\ell\in\mathcal S$. As $\mathcal S$ is unbounded,
Corollary~\ref{cor:detect-presilting} implies that $M$ is
presilting. Since $P\simeq M$ in $\Kcat$, the complex
$P$ is presilting as well.
\end{proof}

We now apply the lifting lemma to recover the presilting classes.
For a completed basic $K$-algebra $A$, let
\[
	\Gset(A)=\{g(T):T\text{ is a two-term presilting complex over }A\}.
\]
Here $T$ need not be basic: multiplicities are part of the class.

\begin{theorem}[Recovery of presilting classes]
\label{thm:presilting-classes}
For $2\le\ell\le\ell'$, the transition functors induce inclusions
\[
    \Gset(A_{\ell'})\subseteq\Gset(A_\ell).
\]
Moreover,
\begin{equation}\label{eq:class-intersection}
    \Gset(A)=\bigcap_{\ell\ge2}\Gset(A_\ell).
\end{equation}
For every $r\geq 0$, there exists an integer $m_r\geq 2$ such that
\begin{equation}\label{eq:bounded-classes}
    \Gset(A_\ell)\cap B_r
    =\Gset(A)\cap B_r,
    \qquad(\ell\geq m_r),
\end{equation}
where
\[
    B_r=\{\delta\in\ZZ^{\quiver_0}:
                  \norm{\delta}\leq r\}.
\]
\end{theorem}
\begin{proof}
We first establish the compatibility of the presilting classes
with the transition functors. For $2\leq\ell\leq\ell'$, we have
\[
    \rad A_{\ell'}=J/J^{\ell'},
    \qquad
    A_\ell\simeq
    A_{\ell'}/(\rad A_{\ell'})^\ell.
\]
Thus, $\rho_{\ell,\ell'}$ is the $\ell$-th radical truncation
functor of the completed basic algebra $A_{\ell'}$. By
Lemma~\ref{lem:truncation-presilting}, it preserves
presiltingness and $g$-vectors. The same lemma applies to the
truncation from $A$ to $A_\ell$. Consequently,
\[
    \Gset(A)\subseteq\Gset(A_{\ell'})
    \subseteq\Gset(A_\ell)
    \qquad(2\leq\ell\leq\ell').
\]
In particular, the finite-level sets decrease with $\ell$,
and
\[
    \Gset(A)\subseteq\bigcap_{\ell\ge2}\Gset(A_\ell).
\]

We prove the reverse inclusion. Let
\[
    \delta\in\bigcap_{\ell\ge2}\Gset(A_\ell).
\]
For each $\ell\ge2$, consider a minimal two-term presilting
complex $P^{(\ell)}$ over $A_\ell$ with $g(P^{(\ell)})=\delta$.
Set
\[
    R^-=P(\delta_-),\qquad R^+=P(\delta_+).
\]
By Lemma~\ref{lem:truncated-terms}, applied to the finite-dimensional
basic algebra $A_\ell$, the two projective terms of $P^{(\ell)}$
have no common indecomposable projective direct summand. Write
\[
    (P^{(\ell)})^{-1}\simeq
    \bigoplus_{i\in\quiver_0}(A_\ell e_i)^{\oplus m_i^-},
    \qquad
    (P^{(\ell)})^0\simeq
    \bigoplus_{i\in\quiver_0}(A_\ell e_i)^{\oplus m_i^+}.
\]
Since $m_i^-m_i^+=0$ and
$\delta_i=m_i^+-m_i^-$, we have
$m_i^-=\max\{-\delta_i,0\}$ and
$m_i^+=\max\{\delta_i,0\}$. Thus, the projective terms are
isomorphic to $R^-_\ell$ and $R^+_\ell$, respectively.
After fixing these identifications, we regard every
$P^{(\ell)}$ as a complex
\[
    P^{(\ell)}
    =
    \bigl(R^-_\ell\xrightarrow{d^{(\ell)}}R^+_\ell\bigr).
\]

Fix $2\le\ell\le\ell'$. By compatibility of the transition
functors with the presilting condition and with $g$-vectors,
$\rho_{\ell,\ell'}P^{(\ell')}$ is a two-term presilting complex
over $A_\ell$ with $g$-vector $\delta$. The same is true of
$P^{(\ell)}$. Since $A_\ell$ is finite-dimensional and basic,
Theorem~\ref{thm:finite-g-injective} implies that
\[
    \rho_{\ell,\ell'}P^{(\ell')}
    \simeq P^{(\ell)}
    \qquad\text{in }\Kl.
\]
Here the finite-dimensional injectivity theorem applies without
a basicness assumption; in particular, multiplicities of
indecomposable summands are retained.

It follows that the family
$\{P^{(\ell)}\}_{\ell\ge2}$ satisfies the compatibility
hypothesis of Lemma~\ref{lem:fixed-term-lifting}, with fixed
projective terms $R^-$ and $R^+$. Since the set of levels
$\ZZ_{\ge2}$ is unbounded, that lemma provides a minimal
two-term complex
\[
    P=(R^-\xrightarrow{d}R^+)
\]
over $A$ such that
\[
    P_\ell\simeq P^{(\ell)}
    \qquad\text{in }\Kl
    \quad\text{for every }\ell\ge2.
\]
In particular, every $P_\ell$ is presilting. By
Corollary~\ref{cor:detect-presilting}, $P$ is presilting.
Furthermore, its projective terms yield
\[
    g(P)=[R^+]-[R^-]=\delta.
\]
This proves the reverse inclusion in
\eqref{eq:class-intersection}.

It remains to prove the uniform stabilization
\eqref{eq:bounded-classes}. Since $\quiver_0$ is finite,
the set $B_r$ is finite. For every
\[
    \delta\in B_r\setminus\Gset(A),
\]
the equality \eqref{eq:class-intersection} provides a level
$\ell(\delta)\geq 2$ such that
\[
    \delta\notin\Gset(A_{\ell(\delta)}).
\]
Since the sets $\Gset(A_\ell)$ decrease with $\ell$, the same
class is absent from $\Gset(A_\ell)$ for every
$\ell\ge\ell(\delta)$. Define
\[
    m_r=
    \max\Bigl(
       \{2\}\cup
       \{\ell(\delta):
          \delta\in B_r\setminus\Gset(A)\}
    \Bigr).
\]
This maximum is well-defined because $B_r$ is finite.
For every $\ell\ge m_r$, no element of
$B_r\setminus\Gset(A)$ belongs to $\Gset(A_\ell)$.
On the other hand, we already know that
$\Gset(A)\subseteq\Gset(A_\ell)$. Hence,
\[
    \Gset(A_\ell)\cap B_r
    =\Gset(A)\cap B_r,
\]
as required.
\end{proof}

\subsection{Recovery of cones and supports}

We now pass from individual presilting $g$-vectors to their cones.
We first record the integral structure of a presilting cone,
including the primitivity of its ray generators. This will allow
us to identify the rays of the finite-level cones.

\begin{corollary}[Lattice points in a presilting cone]
\label{cor:cone-lattice}
Let
\[
    P=P_1\oplus\cdots\oplus P_s
\]
be a basic two-term presilting complex, with each $P_i$
indecomposable. Then
\[
    C(P)\cap\ZZ^{\quiver_0}
    =
    \left\{
       \sum_{i=1}^s a_i g(P_i):
       a_i\in\ZZ_{\ge0}
    \right\}.
\]
Moreover, every lattice point of $C(P)$ is the $g$-vector
of a unique isomorphism class of objects in $\add P$.
In particular, $g(P_i)$ is the primitive integral generator
of the ray $\RR_{\ge0}g(P_i)$ for every $i$.
\end{corollary}
\begin{proof}
	By Proposition~\ref{prop:summands}, $P_\ell$ is basic for all
sufficiently large $\ell$, and by
Lemma~\ref{lem:truncation-presilting}, it is presilting.
It follows from \cite[Theorem~2.27]{AI12} and \cite[Proposition~3.3(a)]{AIR14} that the $g$-vectors of the indecomposable summands of $P_\ell$ are part of a $\ZZ$-basis. Since
truncation preserves $g$-vectors by
Lemma~\ref{lem:truncation-presilting}, the vectors
$g(P_1),\ldots,g(P_s)$ are also part of a $\ZZ$-basis.
The asserted equality and primitivity follow, while uniqueness follows from the Krull--Schmidt property of $\Kcat$.
\end{proof}

Recall that $\Fan(A)$ denotes the $g$-vector fan of $A$, which is the collection of $g$-vector cones of two-term presilting
complexes, and $|\Fan(A)|$ denotes its support.
\begin{theorem}[Persistent cones]\label{thm:persistent-cones}
    As collections of cones in $\RR^{\quiver_0}$,
    \begin{equation}\label{eq:persistent-cones}
        \Fan(A)
        =\bigcup_{m\ge2}\bigcap_{\ell\ge m}\Fan(A_\ell)
        =\bigcap_{m\ge2}\bigcup_{\ell\ge m}\Fan(A_\ell).
    \end{equation}
    In particular, a cone belongs to $\Fan(A)$ if and only if
    it occurs at infinitely many finite levels. In this case, it occurs at all sufficiently large levels.

    Moreover, for every $r\ge0$, there exists $m_r\ge2$ such that
    \[
        C\in\Fan(A_\ell)
        \quad\Longleftrightarrow\quad
        C\in\Fan(A)
    \]
    for every $\ell\ge m_r$ and every pointed rational polyhedral cone $C$ whose primitive
    integral ray generators all belong to the finite set
    \[
        B_r=\{v\in\ZZ^{\quiver_0}:\norm{v}\le r\}.
    \]
\end{theorem}

\begin{proof}
    We first establish that every cone in $\Fan(A)$ belongs to
    $\Fan(A_\ell)$ for all sufficiently large $\ell$.
    Consider a cone $C(P)$, where
    \[
        P=P_1\oplus\cdots\oplus P_s
    \]
    is a basic two-term presilting complex over $A$, with each
    $P_i$ indecomposable. The zero cone belongs to every fan, so
    we may assume that $s>0$.
    Since $P$ is presilting, so is each $P_i$.
    Thus, applying Proposition~\ref{prop:summands} to
    $P_1,\ldots,P_s$, we conclude that, for all sufficiently
    large $\ell$, their truncations are indecomposable and
    pairwise non-isomorphic. By
    Lemma~\ref{lem:truncation-presilting}, $P_\ell$ is also
    presilting. Moreover, by Proposition~\ref{prop:summands}, $P_\ell$ is basic for all sufficiently
    large $\ell$. Since truncation preserves $g$-vectors, we
    obtain
    \[
        C(P_\ell)
        =\sum_{i=1}^s\RR_{\ge0}g((P_i)_\ell)
        =\sum_{i=1}^s\RR_{\ge0}g(P_i)
        =C(P).
    \]
    Consequently,
    \[
        \Fan(A)\subseteq
        \bigcup_{m\ge2}\bigcap_{\ell\ge m}\Fan(A_\ell).
    \]

    We now prove the reverse inclusion
    \[
        \bigcap_{m\ge2}\bigcup_{\ell\ge m}\Fan(A_\ell)
        \subseteq\Fan(A).
    \]
    Let $C\ne\{0\}$ be a cone that occurs in $\Fan(A_\ell)$
    for infinitely many $\ell\geq 2$. Denote by
    $v_1,\ldots,v_s$ the primitive integral ray generators of $C$.
    For every $\ell$ such that $C\in\Fan(A_\ell)$, consider a basic
    two-term presilting complex over $A_\ell$ of the form
    \[
        P^{(\ell)}
        =P_1^{(\ell)}\oplus\cdots\oplus P_s^{(\ell)}
    \]
    with $C(P^{(\ell)})=C$. By
    Corollary~\ref{cor:cone-lattice}, after reordering the
    summands if necessary, we have
    \[
        g(P_i^{(\ell)})=v_i,
        \qquad(1\le i\le s).
    \]
    In particular, $g(P^{(\ell)})=\delta:=v_1+\ldots+v_s$.
    Since $C$ occurs at infinitely many levels, for every
    $k\ge2$ there exists $\ell\ge k$ such that
    $C\in\Fan(A_\ell)$. The nesting
    $\Gset(A_\ell)\subseteq\Gset(A_k)$ therefore implies
    $\delta\in\Gset(A_k)$. Theorem~\ref{thm:presilting-classes}
    consequently provides a two-term presilting complex $P$
    over $A$ satisfying $g(P)=\delta$. Thus,
    Theorem~\ref{thm:finite-g-injective} implies that for sufficiently
    large $\ell$ such that $C\in\Fan(A_\ell)$, we have
    \[
        P_\ell\simeq P^{(\ell)}
    \]
    in $\Kl$.

    By Proposition~\ref{prop:summands}, the truncation of a
    basic representative of $P$ is basic for all sufficiently
    large $\ell$. Since $P_\ell\simeq P^{(\ell)}$ is basic
    for arbitrarily large $\ell$, it follows that $P$ is basic.
    Consequently, for every sufficiently large $\ell$ such that
    $C\in\Fan(A_\ell)$, we have
    \[
        C(P)=C(P_\ell)=C(P^{(\ell)})=C.
    \]
    Thus, $C\in\Fan(A)$. The zero cone belongs to every fan,
    so the reverse inclusion follows. Together with the first
    inclusion established above, this shows that
    \[
        \Fan(A)
        =\bigcup_{m\ge2}\bigcap_{\ell\ge m}\Fan(A_\ell)
        =\bigcap_{m\ge2}\bigcup_{\ell\ge m}\Fan(A_\ell),
    \]
    which proves \eqref{eq:persistent-cones}.

    It remains to prove the uniform stabilization. Consider $r\ge0$.
    Since $\quiver_0$ is finite, the set
    \[
        B_r=\{v\in\ZZ^{\quiver_0}:\norm{v}\le r\}
    \]
    is finite. Consequently, there are only finitely many
    cones generated by subsets of $B_r$.
    By \eqref{eq:persistent-cones}, for each such cone $C$,
    membership in $\Fan(A_\ell)$ is eventually constant:
    it is eventually true if $C\in\Fan(A)$, and eventually
    false otherwise. Since only finitely many cones are
    under consideration, a single level $m_r$ suffices for
    all of them. This proves the uniform stabilization.
\end{proof}

The preceding theorem characterizes the cones that persist under
truncation. The cone collections need not be nested, but their
supports satisfy natural inclusions. The next corollary identifies
the intersection of these supports on rational points and characterizes which real points are recovered.

\begin{corollary}[Recovery of the support]
\label{cor:rational-support}
    The supports satisfy
    \[
        |\Fan(A)|\subseteq
        |\Fan(A_{\ell'})|\subseteq|\Fan(A_\ell)|
        \qquad(2\le\ell\le\ell'),
    \]
    and
    \[
        |\Fan(A)|\cap\QQ^{\quiver_0}
        =
        \left(\bigcap_{\ell\ge2}|\Fan(A_\ell)|\right)
        \cap\QQ^{\quiver_0}.
    \]

    Let $x\in\RR^{\quiver_0}$ belong to every finite-level support.
    Write $C_\ell(x)$ for the smallest cone of $\Fan(A_\ell)$ containing
    $x$, and $h_\ell(x)$ for the sum of the $\ell^1$-norms of its
    primitive integral ray generators, with $h_\ell(0)=0$. Then
    $C_{\ell'}(x)\subseteq C_\ell(x)$ for $\ell'\ge\ell$, and
    $h_\ell(x)$ is nondecreasing. Moreover, $x\in|\Fan(A)|$ if and
    only if the cones $C_\ell(x)$ are eventually constant, or equivalently,
    if and only if the sequence $h_\ell(x)$ is bounded.
\end{corollary}

\begin{proof}
    We first establish the inclusions
    \[ 
        |\Fan(A_{\ell'})|\subseteq|\Fan(A_\ell)|
        \qquad(2\le\ell\le\ell').
    \]
    Let $P=P_1\oplus\cdots\oplus P_r$ be a basic two-term
    presilting complex over $A_{\ell'}$, with indecomposable
    summands $P_i$. By the transition-preservation argument
    in the proof of Theorem~\ref{thm:presilting-classes},
    the truncation
    \[ 
        P_\ell=\rho_{\ell,\ell'}P
    \]
    is presilting and satisfies
    \[ 
        g(\rho_{\ell,\ell'}P_i)=g(P_i).
    \]
    Let $Q$ be the basic representative of $P_\ell$. Since
    $\Kl$ is Krull--Schmidt, every indecomposable
    summand of $P_\ell$ occurs in $Q$. By additivity of
    $g$-vectors, for each $i$ we have
    \[ 
        g(P_i)=g(\rho_{\ell,\ell'}P_i)\in C(Q).
    \]
    Hence, $C(P)\subseteq C(Q)$, which proves the asserted
    inclusion of supports.

    For $x\in|\Fan(A)|$, let $P$ be a basic two-term
    presilting complex over $A$ such that $x\in C(P)$.
    By Theorem~\ref{thm:persistent-cones}, there exists an
    integer $L$ such that $C(P)\in\Fan(A_\ell)$ for
    every $\ell\ge L$. Hence, $x$ belongs to
    $|\Fan(A_\ell)|$ for every $\ell\ge L$. If
    $2\le\ell<L$, the inclusion
    $|\Fan(A_L)|\subseteq|\Fan(A_\ell)|$ implies that $x$
    belongs to $|\Fan(A_\ell)|$ as well. Thus,
    \[ 
        |\Fan(A)|\subseteq
        \bigcap_{\ell\ge2}|\Fan(A_\ell)|.
    \]

    For the reverse inclusion on rational points, let
    \[ 
        v\in
        \left(\bigcap_{\ell\ge2}|\Fan(A_\ell)|\right)
        \cap\QQ^{\quiver_0}.
    \]
    Fix a positive integer $t$ such that
    $tv\in\ZZ^{\quiver_0}$. For every $\ell\ge2$, there
    is a basic two-term presilting complex $P^{(\ell)}$
    over $A_\ell$ whose cone contains $v$. Since $tv$ is
    an integral point of $C(P^{(\ell)})$, Corollary~
    \ref{cor:cone-lattice} implies that $tv$ is the
    $g$-vector of an object in $\add P^{(\ell)}$. In
    particular,
    \[ 
        tv\in\Gset(A_\ell)
        \qquad\text{for every }\ell\ge2.
    \]
    Theorem~\ref{thm:presilting-classes} yields a two-term
    presilting complex $Q$ over $A$ satisfying
    $g(Q)=tv$. By additivity of $g$-vectors and the
    definition of $C(Q)$ for a nonbasic complex, we have
    $g(Q)\in C(Q)$. Since $t>0$, it follows that
    \[ 
        v\in C(Q)\subseteq|\Fan(A)|.
    \]
    This proves the reverse inclusion on rational points.

For a point in the support of a simplicial fan, the smallest cone
containing it is the unique cone containing it in its relative interior.
Now fix $2\le\ell\le\ell'$ and assume $x\ne0$. Let
$P=\bigoplus_iP_i$ be a basic presilting complex over $A_{\ell'}$
with $C(P)=C_{\ell'}(x)$, and let $Q$ be the basic representative of
$\rho_{\ell,\ell'}P$. In $x=\sum_i\lambda_i g(P_i)$
every $\lambda_i$ is positive. Each indecomposable summand of $Q$
occurs in the reduction of some $P_i$, so its coefficient in $x$
is positive as well. Thus $C_\ell(x)=C(Q)\supseteq C(P)$.
Applying Lemma~\ref{lem:truncated-terms} over the completed basic algebra
$A_\ell$, each vertex projective occurs in at most one degree of a
minimal presilting complex. The norms of the
$g$-vectors of its summands therefore add. Every summand of $Q$
occurs at least once in the reduction of $P$. The equality
$g(\rho_{\ell,\ell'}P)=g(P)$ and the additivity of the norms
on the summands of $\rho_{\ell,\ell'}P$ therefore imply
$h_{\ell'}(x)=\norm{g(P)}\ge\norm{g(Q)}=h_\ell(x)$.

If $x\in|\Fan(A)|$, the smallest cone over $A$ containing $x$ occurs
at every sufficiently high level by Theorem~\ref{thm:persistent-cones}.
Since $x$ lies in its relative interior, it then equals $C_\ell(x)$.
Conversely, an eventually constant cone belongs to $\Fan(A)$ by the
same theorem. Eventual constancy bounds $h_\ell(x)$. If the integers
$h_\ell(x)$ are bounded, only finitely many lattice vectors can be
primitive generators of the $C_\ell(x)$. The decreasing sequence of
cones therefore stabilizes. For $x=0$ the cone is $\{0\}$ at every level.
\end{proof}

The cone collections themselves need not be nested. In
Example~\ref{ex:source-loops}, every nonzero point of the ray generated by $g(Y^{(\ell+1)})$
lies in the interior of the two-dimensional cone generated by
$g(Y^{(\ell)})$ and $\mathbf e_2$ at level $\ell$. The preceding
criterion does not identify the intersection of the supports on all
real points without a boundedness hypothesis. Indeed, if $x$ belongs
to all finite-level supports and $h_\ell(x)$ is unbounded, the ray
through $x$ meets $|\Fan(A)|$ only at the origin.

\section{Completions and mutation}\label{sec:mutation}

We study the existence of silting completions and the behavior of
mutation under radical truncation. We first characterize the
existence of a completion in terms of the sizes of finite-level
complements. We then study the second complement of an almost
complete presilting complex and, when both completions exist, the
exchange triangle relating them. Throughout this section, a
\emph{completion} of a basic two-term presilting complex $U$ means
a basic two-term silting complex of the form $U\oplus V$; the
complex $V$ is called a \emph{complement} of $U$ and is allowed to be zero.

The truncation functors preserve two-term silting complexes. Indeed,
they are induced by tensoring degreewise with a quotient algebra, so
they preserve mapping-cone triangles. They also preserve
presiltingness by Lemma~\ref{lem:truncation-presilting}. If $S$ is
silting over $A$, then $A\in\thick(S)$; applying the truncation
functor therefore yields $A_\ell\in\thick(S_\ell)$, and hence
$\thick(S_\ell)=\Kl$. The same argument applies to the
transition functors $\rho_{\ell,\ell'}$. Truncation need not
preserve basicness, but Proposition~\ref{prop:summands} establishes that
it preserves the indecomposability and pairwise non-isomorphism
of any fixed finite collection of indecomposable summands of a
two-term presilting complex, once the truncation level is sufficiently
high.

\subsection{Bounded complements}

Consider a basic two-term presilting complex $U$. We measure the size
of a finite-level complement by the $\ell^1$-norm of its
$g$-vector. By Proposition~\ref{prop:summands}, there exists
$m\ge2$ such that for every $\ell\ge m$, $U_\ell$ is basic and has the same number of
indecomposable summands as $U$. For
$\ell\ge m$, set
\begin{equation}\label{eq:completion-size}
\begin{split}
 b_\ell(U)
 &=\min\bigl\{\norm{g(V)}:
 U_\ell\oplus V\text{ is a basic two-term silting complex over }A_\ell\bigr\},\\
 b_A(U)
 &=\min\bigl\{\norm{g(V)}:
 U\oplus V\text{ is a basic two-term silting complex over }A\bigr\},
\end{split}
\end{equation}
where the minimum of the empty set is understood to be $+\infty$.
The finite-level sets in the definition of $b_\ell(U)$ are nonempty
by \cite[Proposition~3.3]{AIR14}. Their minima, and the minimum
defining $b_A(U)$ whenever $U$ is completable, exist because the
values lie in $\ZZ_{\ge0}$. 
\begin{theorem}[Bounded complements]\label{thm:bounded-completion}
The sequence $b_\ell(U)$ is nondecreasing for $\ell\ge m$, and
\begin{equation}\label{eq:completion-limit}
 \lim_{\ell\to\infty}b_\ell(U)=b_A(U).
\end{equation}
In particular, $U$ admits a completion over $A$ if and only if the sequence
$\{b_\ell(U)\}_{\ell\ge m}$ is bounded. In this case, the sequence is eventually constant; otherwise, it converges to $+\infty$.

Moreover, for every $r\ge0$ and all sufficiently large $\ell$,
truncation induces a bijection from the isomorphism classes of
complements $V$ of $U$ with $\norm{g(V)}\le r$ onto the isomorphism
classes of complements of $U_\ell$ satisfying the same bound.
\end{theorem}

\begin{proof}
We first establish the monotonicity of $b_\ell(U)$. Let $m\le\ell\le\ell'$, and
let $V'$ be a complement of $U_{\ell'}$ for which
$b_{\ell'}(U)=\norm{g(V')}$. Thus, $U_{\ell'}\oplus V'$ is a basic two-term
silting complex over $A_{\ell'}$. By Lemma~\ref{lem:truncation-presilting} and
the preservation of siltingness under truncation, the complex
$U_\ell\oplus\rho_{\ell,\ell'}V'$ is a two-term silting complex over $A_\ell$.
Since $U_\ell$ is basic, its basic representative is of the form
$U_\ell\oplus W$, where $W$ is a complement of $U_\ell$ occurring as a direct
summand of $\rho_{\ell,\ell'}V'$. Consider $\rho_{\ell,\ell'}V'\simeq W\oplus W'$
in $\Kl$, with $W$ and $W'$ represented by minimal complexes. Their direct sum is then a
minimal representative of the presilting complex $\rho_{\ell,\ell'}V'$. By
Lemma~\ref{lem:truncated-terms} applied over $A_\ell$, its terms in degrees $-1$ and $0$ have no common
indecomposable projective direct summand. Consequently, for every vertex $i$,
the integers $g(W)_i$ and $g(W')_i$ are both nonnegative, both nonpositive, or
one of them vanishes, and therefore
\[
	\norm{g(\rho_{\ell,\ell'}V')}
	=\norm{g(W)}+\norm{g(W')}.
\]
Since truncation preserves $g$-vectors, the left-hand side equals
$\norm{g(V')}=b_{\ell'}(U)$. Hence,
\[
	b_\ell(U)\le\norm{g(W)}\le b_{\ell'}(U).
\]
This proves that $b_\ell(U)$ is nondecreasing. Accordingly, the limit
$L=\lim_{\ell\to\infty}b_\ell(U)$ exists in $[0,+\infty]$.

\smallskip
\noindent\emph{Step 1: The inequality $L\le b_A(U)$.} The case $b_A(U)=+\infty$ is
immediate. Otherwise, fix a complement $V$ of $U$ over $A$ satisfying
$\norm{g(V)}=b_A(U)$. By Proposition~\ref{prop:summands}, the complex
$(U\oplus V)_\ell=U_\ell\oplus V_\ell$ is basic for all sufficiently large
$\ell$, and it is silting by the preservation of siltingness under truncation.
Therefore, $b_\ell(U)\le\norm{g(V_\ell)}=\norm{g(V)}=b_A(U)$ for every such
$\ell$, whence $L\le b_A(U)$.

\smallskip
\noindent\emph{Step 2: The inequality $b_A(U)\le L$.} 
The case $L=+\infty$ is immediate. Otherwise, assume that
$L<+\infty$. Since $b_\ell(U)$ is a nondecreasing sequence of integers
converging to $L$, the set
\[
	\mathcal S=\{\ell\ge m : b_\ell(U)=L\}
\]
is unbounded. For each $\ell\in\mathcal S$, consider a complement $V^{(\ell)}$ of
$U_\ell$ satisfying $\norm{g(V^{(\ell)})}=L$. Since only finitely many vectors
in $\ZZ^{\quiver_0}$ have norm $L$, we may replace $\mathcal S$ by an unbounded
subset on which $g(V^{(\ell)})=\delta$ for a fixed $\delta$.

Fix $k\ge2$ and consider $\ell\in\mathcal S$ with $\ell\ge k$. The complex
$\rho_{k,\ell}V^{(\ell)}$ is two-term presilting and has $g$-vector $\delta$.
Hence, $\delta\in\Gset(A_k)$. Since $k\ge2$ was arbitrary,
Theorem~\ref{thm:presilting-classes} produces a two-term presilting complex $V$
over $A$ with $g(V)=\delta$. For each $\ell\in\mathcal S$, the complexes
$V_\ell$ and $V^{(\ell)}$ are two-term presilting over $A_\ell$ and have
$g$-vector $\delta$, which by Theorem~\ref{thm:finite-g-injective} implies that
$V_\ell\simeq V^{(\ell)}$. Consequently, $U_\ell\oplus V_\ell$ is a basic two-term
silting complex over $A_\ell$ for every $\ell\in\mathcal S$.

Since these truncations are presilting on the unbounded set $\mathcal S$, it follows from Corollary~\ref{cor:detect-presilting} that $U\oplus V$ is presilting. Let
\[
	U\oplus V\simeq\bigoplus_{j=1}^{s}P_j^{\oplus m_j}
\]
be its Krull--Schmidt decomposition, so that the $P_j$ are pairwise
non-isomorphic and indecomposable. Since $P_j$ is presilting,
Proposition~\ref{prop:summands} implies that the truncations $(P_j)_\ell$ remain
indecomposable and pairwise non-isomorphic for all sufficiently large $\ell$.
Fix such a level $\ell$ belonging to $\mathcal S$. Since $U_\ell\oplus V_\ell$ is
basic with $n$ indecomposable summands, it follows that $m_j=1$ for every $j$
and that $s=n$. Therefore, $U\oplus V$ is complete, and hence silting by
Theorem~\ref{thm:complete-silting}. Thus, $V$ is a complement of $U$ over $A$, and
\[
	b_A(U)\le\norm{g(V)}=\norm{\delta}=L.
\]

Moreover, if the sequence $\{b_\ell(U)\}_{\ell\ge m}$ is bounded, then $L<+\infty$, and the above argument yields a completion for $U$ over $A$. Conversely, if $U$ admits a completion over $A$, then $b_A(U)<+\infty$. Thus, in this case, since $L<+\infty$, the sequence $\{b_\ell(U)\}_{\ell\ge m}$ is bounded. The last assertion follows from the monotonicity of the sequence.

Now fix $r\ge0$. If a vector $\delta$ occurs as the $g$-vector of a
complement at arbitrarily large levels, the construction in Step~2
applies with those levels as $\mathcal S$; it requires only the
recurrence of $\delta$, not the minimality of its norm. Thus
$\delta$ is the $g$-vector of a complement of $U$. Conversely, each
complement of $U$ reduces to a complement at all sufficiently large
levels by Proposition~\ref{prop:summands}. Only finitely many lattice
vectors have norm at most $r$. By Theorem~\ref{thm:g-injective}, there
are therefore only finitely many isomorphism classes of complements of
$U$ satisfying the bound. Moreover, every vector in the bound not
realized by such a complement occurs at only finitely many levels.
Consequently, beyond a common level precisely the same vectors occur
as $g$-vectors of complements over $A_\ell$ and over $A$.
Truncation preserves these vectors and induces the claimed bijection by
Theorems~\ref{thm:g-injective} and~\ref{thm:finite-g-injective}.
\end{proof}

\begin{example}[An almost complete complex with no completion]
\label{ex:no-completion}
Let $Q$ have arrows $1\xrightarrow{a}2\xrightarrow{b}3$ and two loops
$x,y$ at vertex $2$, as depicted below. Write paths from left to right
and set
\begin{center}
\begin{tikzpicture}[baseline=(current bounding box.center)]
    \node[example vertex] (v1) at (0,0) {$1$};
    \node[example vertex] (v2) at (2.5,0) {$2$};
    \node[example vertex] (v3) at (5,0) {$3$};
    \draw[example arrow] (v1) -- node[midway,above=2pt] {$a$} (v2);
    \draw[example arrow] (v2) -- node[midway,above=2pt] {$b$} (v3);
    \draw[example arrow] (v2.north west)
        .. controls +(-0.7,1.05) and +(0.7,1.05) ..
        node[midway,above=2pt] {$x$} (v2.north east);
    \draw[example arrow] (v2.south west)
        .. controls +(-0.7,-1.05) and +(0.7,-1.05) ..
        node[midway,below=2pt] {$y$} (v2.south east);
\end{tikzpicture}
\end{center}
\[
    A=K\langle\!\langle Q\rangle\!\rangle/\overline{(ab,ay,xy,xb)},
    \qquad P_i=Ae_i,\qquad U=P_1[1]\oplus P_3.
\]
Every path from $1$ to $3$ vanishes in $A$, and hence $\Hom_A(P_1,P_3)=0$.
Thus, $U$ is a two-term presilting complex with two indecomposable
summands, and hence is almost complete.
The surviving paths from $1$ to $2$ are $ax^j$, and those from $2$ to $3$
are $y^jb$, with $j\ge0$. Thus,
\[
    \Hom_{\Kcat}(P_2,U)\simeq K[[y]]b,\qquad
    \Hom_{\Kcat}(U,P_2[1])\simeq aK[[x]].
\]
In particular, $\Hom_{\Kcat}(A,U)$ and $\Hom_{\Kcat}(U,A[1])$ are
infinite-dimensional. Since $\End_{\Kcat}(U)\simeq K\times K$, both
$\Hom_{\Kcat}(U',U)$ and $\Hom_{\Kcat}(U,U')$ are finite-dimensional
for every $U'\in\add U$. Thus, no map $A\to U'$ can induce a surjection
$\Hom_{\Kcat}(U',U)\to\Hom_{\Kcat}(A,U)$, and $A$ has no left
$\add U$-approximation. Dually, $A[1]$ has no right $\add U$-approximation.
We establish the nonexistence of a completion directly by computing
$b_\ell(U)$ for every $\ell\ge2$. Since $U_\ell$ is basic with two
indecomposable summands for every $\ell\ge2$, we may set $m=2$ in
\eqref{eq:completion-size}. Fix $\ell\ge2$, write
$Q_i=A_\ell e_i$, and let $k=\ell-1$. The maps represented by the
paths $ax^j$ and $y^jb$, for $0\le j<k$, form bases of
$\Hom(Q_1,Q_2)$ and $\Hom(Q_2,Q_3)$, respectively. Let
$f:Q_1^{\oplus k}\to Q_2$ and $h:Q_2\to Q_3^{\oplus k}$ have these
respective components. We claim that the two complements of
$U_\ell=Q_1[1]\oplus Q_3$ are
\[ C=(Q_1^{\oplus k}\xrightarrow{f}Q_2),\qquad D=(Q_2\xrightarrow{h}Q_3^{\oplus k}). \]

For $U_\ell\oplus C$, every map from its degree $-1$ term to its
degree $0$ term has zero component in $Q_3$, since $\Hom(Q_1,Q_3)=0$.
Its components in $Q_2$ are linear combinations of the components of
$f$, so it factors through the differential by an endomorphism of the
source. For $U_\ell\oplus D$, every such map vanishes on $Q_1$ and
factors through the differential by an endomorphism of the target,
using the basis defined by the components of $h$. Formula~\eqref{eq:coker}
therefore implies that both direct sums are presilting. Each direct sum generates $\Kl$. Indeed,
$U_\ell$ already generates $Q_1$ and $Q_3$ up to shifts, and the cone
triangle for $f$ or $h$ implies that $Q_2$ belongs to the corresponding thick subcategory.

Both $C$ and $D$ are minimal and have the indecomposable term $Q_2$
on one side. By Lemma~\ref{lem:minimal}, any nontrivial decomposition
in $\Kl$ would split off $Q_1[1]$ from $C$ or $Q_3$ from $D$.
Since $\End_{A_\ell}(Q_1)=\End_{A_\ell}(Q_3)=K$, the resulting
nonzero inclusion $Q_1\to Q_1^{\oplus k}$ annihilated by $f$, or
nonzero projection $Q_3^{\oplus k}\to Q_3$ annihilating $h$,
would imply a linear dependence among the respective components.
Thus both complexes are indecomposable. Their $g$-vectors
in the vertex basis are $(-k,1,0)$ and $(0,-1,k)$, so they are
distinct from each other and from the summands of $U_\ell$. These
are all the complements by \cite[Corollary~3.8(a)]{AIR14}, and both
vectors have norm $k+1=\ell$. Hence $b_\ell(U)=\ell$ for every
$\ell\ge2$, and Theorem~\ref{thm:bounded-completion} implies that
$U$ has no silting completion over $A$.
\end{example}

\subsection{Second complements}

We begin with a bound on the number of completions of an almost
complete presilting complex. The fan theorem yields a direct proof
of the following result of Kimura. Recall that $n=|\quiver_0|$;
a basic two-term presilting complex is called \emph{almost complete}
if it has $n-1$ indecomposable summands.

\begin{corollary}[{\cite[Lemma~2.10(b)]{Kim24}}]\label{cor:two}
	An almost complete two-term presilting complex is a direct
	summand of at most two non-isomorphic basic two-term silting
	complexes.
\end{corollary}

\begin{proof}
	Let $U$ be an almost complete two-term presilting complex, and set
	\[
		D=C(U),\qquad H=\Span_{\RR}D.
	\]
	It follows from Theorem~\ref{thm:gfan} that $H$ is a hyperplane.
	By \cite[Theorem~2.27]{AI12}, every basic two-term silting
	completion is of the form $U\oplus X$ with $X$ indecomposable.
	Moreover, $g(X)\notin H$ by Theorem~\ref{thm:gfan}.

	Assume that $U\oplus X$ and $U\oplus Y$ are non-isomorphic
	completions with $g(X)$ and $g(Y)$ on the same side of $H$.
	Then $g(X)-c\,g(Y)\in H$ for some $c>0$.
	Every vector in $H$ is a difference of two vectors in $D$.
	Thus, there exist $a,b\in D$ such that
	\[
		g(X)-c\,g(Y)=b-a.
	\]
	Hence,
	\[
		a+g(X)=b+c\,g(Y)
		\in C(U\oplus X)\cap C(U\oplus Y),
	\]
	and this vector lies outside $H$.
	This contradicts Theorem~\ref{thm:gfan}, which implies that
	\[
		C(U\oplus X)\cap C(U\oplus Y)=D.
	\]
	Therefore, there is at most one completion on each side of $H$,
	and hence at most two in total.
\end{proof}

\begin{remark}\label{rem:Kimura's}
	In Corollary~\ref{cor:two}, the bound ``at most two'' cannot be sharpened to ``exactly two''. Indeed, Kimura constructs a completed path algebra with an almost complete two-term presilting complex that admits exactly one basic two-term silting completion, up to isomorphism \cite[Example~2.13]{Kim24}.
\end{remark}

Consider a basic two-term silting complex
\[
 P=X\oplus U,
 \qquad
 U=\bigoplus_{i=1}^{n-1}U_i,
\]
where $X,U_1,\ldots,U_{n-1}$ are indecomposable.
By Proposition~\ref{prop:summands}, there exists $m\ge2$ such
that the displayed summands remain indecomposable and pairwise
non-isomorphic
after truncation at every level $\ell\ge m$.
In particular, $U_\ell$ is almost complete. By
\cite[Corollary~3.8(a)]{AIR14}, it has exactly two indecomposable
complements: $X_\ell$ is one of them; denote the other by
$Y^{(\ell)}$. The superscript distinguishes these finite-level
complexes from truncations of a complex over $A$.

\begin{theorem}[Monotone exchange coefficients]\label{thm:exchange-coefficients}
For every $\ell\ge m$, there are unique nonnegative integers
$a_i(\ell)$ such that
\begin{equation}\label{eq:exchange-class}
 g(Y^{(\ell)})=-g(X)+\sum_{i=1}^{n-1}a_i(\ell)g(U_i).
\end{equation}
Moreover, for every $\ell'\ge\ell\ge m$,
\begin{equation}\label{eq:complement-truncation}
 \rho_{\ell,\ell'}Y^{(\ell')}
 \simeq
 Y^{(\ell)}\oplus\bigoplus_{i=1}^{n-1}
 (U_i)_\ell^{\oplus(a_i(\ell')-a_i(\ell))}.
\end{equation}
In particular, each sequence $a_i(\ell)$ is nondecreasing.
\end{theorem}

\begin{proof}
For each $\ell\ge m$, the two complements $X_\ell$ and
$Y^{(\ell)}$ of $U_\ell$ are related by an exchange triangle
by \cite[Corollary~3.8(b)]{AIR14}. Let $U'_\ell\in\add U_\ell$
be its middle term. Writing
\[
    U'_\ell\simeq\bigoplus_{i=1}^{n-1}
    (U_i)_\ell^{\oplus a_i(\ell)}
\]
and applying the Grothendieck group relation for the triangle, we obtain
\[
    g(Y^{(\ell)})
    =-g(X_\ell)+g(U'_\ell)
    =-g(X)+\sum_{i=1}^{n-1}a_i(\ell)g(U_i).
\]
The vectors $g(X),g(U_1),\ldots,g(U_{n-1})$ form a
$\ZZ$-basis by Theorem~\ref{thm:gfan}. Thus, the
coefficients $a_i(\ell)$ are uniquely determined and nonnegative.

Now, fix $\ell'\ge\ell\ge m$. Since truncation preserves
siltingness, the basic representative of
\[
    U_\ell\oplus\rho_{\ell,\ell'}Y^{(\ell')}
\]
is a basic silting completion of $U_\ell$. As $U_\ell$ is
almost complete, this representative is either
$U_\ell\oplus X_\ell$ or $U_\ell\oplus Y^{(\ell)}$.
Consequently, the Krull--Schmidt property yields a decomposition
\[
    \rho_{\ell,\ell'}Y^{(\ell')}
    \simeq T^{\oplus r}\oplus
    \bigoplus_{i=1}^{n-1}(U_i)_\ell^{\oplus c_i},
\]
where $r\ge1$, $c_i\ge0$, and
$T$ is either $X_\ell$ or $Y^{(\ell)}$.

By additivity of $g$-vectors and their preservation under truncation,
we obtain
\[
    -g(X)+\sum_{i=1}^{n-1}a_i(\ell')g(U_i)
    =r\,g(T)+\sum_{i=1}^{n-1}c_i g(U_i).
\]
Since $g(X),g(U_1),\ldots,g(U_{n-1})$ form a
$\ZZ$-basis, if $T=X_\ell$, comparison of the
coefficients of $g(X)$ implies $-1=r$, a contradiction.
Therefore, $T=Y^{(\ell)}$. Substituting the exchange formula
at level $\ell$, we obtain
\[
    -g(X)+\sum_{i=1}^{n-1}a_i(\ell')g(U_i)
    =-r\,g(X)
      +\sum_{i=1}^{n-1}
      \bigl(r\,a_i(\ell)+c_i\bigr)g(U_i).
\]
A comparison of coefficients in the same basis yields
\[
    r=1,\qquad
    c_i=a_i(\ell')-a_i(\ell)
    \quad(1\le i\le n-1).
\]
Since each $c_i$ is nonnegative, this proves
\eqref{eq:complement-truncation} and the monotonicity of each
sequence $\{a_i(\ell)\}_{\ell\geq m}$.
\end{proof}

The preceding theorem describes how the other finite-level
complement changes under transition functors. The next corollary
characterizes precisely when these complements stabilize and arise
from a second completion over $A$.

\begin{corollary}[Existence of a second complement]\label{cor:second-complement}
In the preceding setting, the following conditions are equivalent:
\begin{enumerate}
 \item[$(i)$] $U$ has a completion over $A$ distinct from
 $U\oplus X$;
 \item[$(ii)$] the set $\{g(Y^{(\ell)}):\ell\ge m\}$ is bounded;
 \item[$(iii)$] each sequence $\{a_i(\ell)\}_{\ell\geq m}$ is bounded;
 \item[$(iv)$] each sequence $\{a_i(\ell)\}_{\ell\geq m}$ is eventually constant;
 \item[$(v)$] there exists $m'\ge m$ such that
 $\rho_{\ell,\ell'}Y^{(\ell')}\simeq Y^{(\ell)}$ whenever
 $\ell'\ge\ell\ge m'$.
\end{enumerate}
In this case, the second complement $Y$ is unique up
to isomorphism and $Y_\ell\simeq Y^{(\ell)}$ for every
sufficiently large $\ell$. Otherwise,
\[
 \norm{g(Y^{(\ell)})}\longrightarrow+\infty.
\]
\end{corollary}

\begin{proof}
Since $g(X),g(U_1),\ldots,g(U_{n-1})$ form a
$\ZZ$-basis, the vectors
\[
    g(Y^{(\ell)})
    =-g(X)+\sum_{i=1}^{n-1}a_i(\ell)g(U_i)
\]
form a bounded set if and only if each sequence $\{a_i(\ell)\}_{\ell\geq m}$ is bounded. Since by Theorem~\ref{thm:exchange-coefficients}, these sequences are nondecreasing and
nonnegative, boundedness is equivalent to eventual constancy.
By \eqref{eq:complement-truncation}, eventual constancy of all
the sequences $\{a_i(\ell)\}_{\ell\geq m}$ implies condition $(v)$. Conversely, assume
$(v)$. We know that $Y^{(\ell)},(U_1)_\ell,\ldots,(U_{n-1})_\ell$ are pairwise
non-isomorphic indecomposable complexes. For $\ell'\ge\ell\ge m'$, the decomposition
\eqref{eq:complement-truncation} and the Krull--Schmidt property imply that
$a_i(\ell')-a_i(\ell)=0$ for every $i$. Thus, each sequence
$\{a_i(\ell)\}_{\ell\geq m}$ is eventually constant, and conditions $(ii)$--$(v)$
are equivalent.

Assume condition $(iv)$. Then there exists $m_0\ge m$ such that any $a_i(\ell)$ is constant for $\ell\geq m_0$ and $n-1\geq i\geq 1$, and denote its
eventual value by $a_i^\ast$. Set
\[
    \delta=-g(X)+\sum_{i=1}^{n-1}a_i^\ast g(U_i).
\]
For each $k\ge2$, consider $\ell'\ge\max\{k,m_0\}$.
Then $\rho_{k,\ell'}Y^{(\ell')}$ is a two-term presilting
complex over $A_k$ with $g$-vector $\delta$. Hence,
$\delta\in\Gset(A_k)$ for every $k\ge2$. By
Theorem~\ref{thm:presilting-classes}, we have
$\delta\in\Gset(A)$. Therefore, there exists a two-term presilting complex $Y$ over $A$ with $g(Y)=\delta$. Since $g(Y_\ell)=g(Y^{(\ell)})$ for $\ell\ge m_0$, Theorem~\ref{thm:finite-g-injective} implies that
\[
    Y_\ell\simeq Y^{(\ell)}.
\]
Thus, $U_\ell\oplus Y_\ell\simeq U_\ell\oplus Y^{(\ell)}$ is a basic two-term silting complex over $A_\ell$ for every $\ell\ge m_0$. Corollary~\ref{cor:detect-presilting} therefore implies that
$U\oplus Y$ is presilting over $A$.

Consider the Krull--Schmidt decomposition
\[
    U\oplus Y\simeq\bigoplus_{j=1}^r P_j^{\oplus d_j}.
\]
Then it follows from Proposition \ref{prop:summands} that for all sufficiently large $\ell$, the complexes $(P_j)_\ell$ are indecomposable and pairwise non-isomorphic. For such $\ell$,
\[
    U_\ell\oplus Y_\ell
    \simeq\bigoplus_{j=1}^r(P_j)_\ell^{\oplus d_j}.
\]
Since $U_\ell\oplus Y_\ell$ is basic with $n$ indecomposable
summands, the Krull--Schmidt property forces $d_j=1$ for
every $j$ and $r=n$. Thus, $U\oplus Y$ is itself basic with
$n$ indecomposable summands. Theorem~\ref{thm:complete-silting}
now implies that $U\oplus Y$ is silting.

Finally, $Y$ is not isomorphic to $X$. Indeed, if
$Y\simeq X$, then
\[
    g(X)=-g(X)+\sum_{i=1}^{n-1}a_i^\ast g(U_i),
\]
contradicting the linear independence of
$g(X),g(U_1),\ldots,g(U_{n-1})$. Thus, $U\oplus Y$ is a
second completion.

Conversely, assume condition $(i)$ and let $U\oplus Y$ be a second completion over $A$. The summands $U_1,\ldots,U_{n-1},X,Y$ are presilting and
pairwise non-isomorphic. Therefore, Proposition
\ref{prop:summands} implies that their truncations
remain indecomposable and pairwise non-isomorphic for all
sufficiently large $\ell$. In particular, $Y_\ell$ is an
indecomposable complement of $U_\ell$ distinct from $X_\ell$.
Since $U_\ell$ has exactly two indecomposable complements,
it follows that $Y_\ell\simeq Y^{(\ell)}$ for all sufficiently
large $\ell$. Consequently,
$g(Y^{(\ell)})=g(Y)$ eventually, proving condition $(ii)$.

Moreover, uniqueness of the second completion follows from
Corollary~\ref{cor:two}, which shows that $U$ has at most
two non-isomorphic completions. Otherwise, if the equivalent conditions fail, at least one of the
nondecreasing integer sequences $a_i(\ell)$ is unbounded and
therefore tends to $+\infty$. Since
$g(X),g(U_1),\ldots,g(U_{n-1})$ form a basis, the
coordinates of $g(Y^{(\ell)})$ in this basis are unbounded
with norm tending to $+\infty$. The inverse basis
transformation is continuous, so
$\norm{g(Y^{(\ell)})}\to+\infty$.
\end{proof}

In the following examples, we use the path convention that a path
from $i$ to $j$ belongs to $e_iAe_j$. Accordingly,
$\Hom_A(Ae_i,Ae_j)\simeq e_iAe_j$, and we write
$\mathbf e_i=[Ae_i]$ for the standard basis of
$K_0(\proj A)$. In the following two examples, $U=P_2$ is an
almost complete two-term presilting complex with silting completion
$X\oplus U=A$, where $X=P_1$. In the diagrams below, a loop
labelled $x_1,\ldots,x_r$ represents the $r$ distinct loops
$x_1,\ldots,x_r$ at that vertex.

\begin{example}[unbounded exchange coefficients]
\label{ex:source-loops}
Fix an integer $r\ge1$. Let $Q_{\mathrm s}^{(r)}$ have vertices
$1,2$, loops $x_1,\ldots,x_r$ at vertex $1$, and one arrow
$a:1\to2$. Its quiver is depicted below.
\begin{center}
\begin{tikzpicture}[baseline=(current bounding box.center)]
    \node[example vertex] (v1) at (0,0) {$1$};
    \node[example vertex] (v2) at (2.6,0) {$2$};
    \draw[example arrow] (v1) -- node[above] {$a$} (v2);
    \draw[example arrow] (v1.north west)
        .. controls +(-0.65,1.0) and +(0.65,1.0) ..
        node[midway,above=2pt] {$x_1,\ldots,x_r$} (v1.north east);
\end{tikzpicture}
\end{center}
Define
\[
    A_{\mathrm s}^{(r)}
    =K\langle\!\langle Q_{\mathrm s}^{(r)}\rangle\!\rangle,
    \qquad
    A_{\mathrm s,\ell}^{(r)}
    =A_{\mathrm s}^{(r)}/J_{\mathrm s}^{\ell}.
	\]
With our convention for path multiplication, $A_s^{(1)}$ is the algebra in Kimura’s example recalled in Remark~\ref{rem:Kimura's}, with the vertices interchanged.
Consider $P_i:=A_{\mathrm s}^{(r)}e_i$. Let
$\mathcal W_{r,\ell}$ be the set of all words in
$x_1,\ldots,x_r$ of length at most $\ell-2$, including the empty
word, and set
\[
    q_{r,\ell}:=|\mathcal W_{r,\ell}|
    =\sum_{k=0}^{\ell-2}r^k
    =
    \begin{cases}
      \ell-1,&r=1,\\[2pt]
      \dfrac{r^{\ell-1}-1}{r-1},&r\ge2.
    \end{cases}
\]
Since vertex $2$ is a sink,
\[
    \End_{A_{\mathrm s}^{(r)}}(P_2)=K,
    \qquad
    \Hom_{A_{\mathrm s}^{(r)}}(P_1,P_2)
    =
    K\langle\!\langle x_1,\ldots,x_r\rangle\!\rangle a.
\]
At level $\ell$, the morphisms corresponding to the paths
$wa$, for $w\in\mathcal W_{r,\ell}$, form a $K$-basis of
\[
    \Hom_{A_{\mathrm s,\ell}^{(r)}}((P_1)_\ell,(P_2)_\ell).
\]
Consequently, a minimal left
$\add((P_2)_\ell)$-approximation is
\[
    f_\ell=
    (f_{wa})_{w\in\mathcal W_{r,\ell}}^{\,t}:
    (P_1)_\ell\longrightarrow
    (P_2)_\ell^{\oplus q_{r,\ell}},
\]
where $f_{wa}$ denotes the map corresponding to the path $wa$.
Let $Y^{(\ell)}$ be its cone. Since
$(P_1)_\ell\oplus(P_2)_\ell$ is silting and $(P_2)_\ell$
is almost complete, $Y^{(\ell)}$ is the other two-term silting
complement. Its $g$-vector is
\[
    g(Y^{(\ell)})
    =-\mathbf e_1+q_{r,\ell}\mathbf e_2.
\]
Thus, the exchange coefficient is
\[
    a_1(\ell)=q_{r,\ell}.
\]
It is unbounded for every $r\ge1$ (and grows exponentially when
$r\ge2$). By Corollary~\ref{cor:second-complement}, $P_2$
has no second silting completion over $A_{\mathrm s}^{(r)}$,
although every finite-dimensional truncation has a second
complement. Notice that $P_1\oplus P_2=A_{\mathrm s}^{(r)}$
remains a completion, so this example concerns the failure of a
second completion.
\end{example}

\begin{example}[second complement]
\label{ex:target-loops}
Fix an integer $r\ge1$. Let $Q_{\mathrm t}^{(r)}$ have vertices
$1,2$, one arrow $a:1\to2$, and loops
$x_1,\ldots,x_r$ at vertex $2$. Its quiver is depicted below.
\begin{center}
\begin{tikzpicture}[baseline=(current bounding box.center)]
    \node[example vertex] (v1) at (0,0) {$1$};
    \node[example vertex] (v2) at (2.6,0) {$2$};
    \draw[example arrow] (v1) -- node[above] {$a$} (v2);
    \draw[example arrow] (v2.north west)
        .. controls +(-0.65,1.0) and +(0.65,1.0) ..
        node[midway,above=2pt] {$x_1,\ldots,x_r$} (v2.north east);
\end{tikzpicture}
\end{center}
Define
\[
    A_{\mathrm t}^{(r)}
    =K\langle\!\langle Q_{\mathrm t}^{(r)}\rangle\!\rangle,
    \qquad
    A_{\mathrm t,\ell}^{(r)}
    =A_{\mathrm t}^{(r)}/J_{\mathrm t}^{\ell},
    \qquad
    P_i=A_{\mathrm t}^{(r)}e_i.
\]
Writing $F_r:=K\langle\!\langle x_1,\ldots,x_r\rangle\!\rangle$,
we have
\[
    e_2 A_{\mathrm t}^{(r)}e_2=F_r,
    \qquad
    \Hom_{A_{\mathrm t}^{(r)}}(P_1,P_2)=aF_r.
\]
For $w\in F_r$, the map represented by $aw$ is $f_w\circ f_a$.
Thus, $f_a:P_1\to P_2$ is a left $\add(P_2)$-approximation.
If $f_w\circ f_a=f_a$, then $a(w-1)=0$, which forces $w=1$.
Hence, $f_a$ is minimal. Let $Y$ be its cone, represented
by the two-term complex
\[
    Y=(P_1\xrightarrow{f_a}P_2).
\]
By \cite[Theorem~2.31]{AI12}, $P_2\oplus Y$ is two-term silting.
Since $Y$ is minimal and both its terms are indecomposable,
a nontrivial decomposition of $Y$ would yield a chain isomorphism
$Y\simeq P_1[1]\oplus P_2$ by Lemma~\ref{lem:minimal}. This would
force $f_a=0$. Thus, $Y$ is indecomposable, and its $g$-vector
$\mathbf e_2-\mathbf e_1$ distinguishes it from both $P_1$ and $P_2$.
Hence, $Y$ is a second complement of $P_2$ over $A_{\mathrm t}^{(r)}$.

At every finite level, the same path factorization shows that every
morphism $(P_1)_\ell\to(P_2)_\ell$ factors through $f_{a,\ell}$. Moreover,
$f_{a,\ell}$ is minimal: if $u f_{a,\ell}=f_{a,\ell}$, then
$u-1$ belongs to the radical of the endomorphism ring, so $u$
is invertible. Its cone is the other complement of
$(P_2)_\ell$, and
\[
    g(Y_\ell)=-\mathbf e_1+\mathbf e_2,
    \qquad
    a_1(\ell)=1
    \quad\text{for every }\ell\ge2.
\]
Thus, the exchange coefficient is constant at all levels, in
agreement with the existence of the second completion over
$A_{\mathrm t}^{(r)}$.
\end{example}

\begin{remark}
The loop-and-arrow configurations in Examples~\ref{ex:source-loops}
and~\ref{ex:target-loops} are length-one instances of the cycle
configurations considered by Kaipel--Labardini-Fragoso--Terland
\cite[Lemmas~3.1 and~3.2]{KLT26}. These results concern immutability and
two-term silting-finiteness. The present examples complement them
by computing the finite-level minimal approximations and the
associated exchange coefficients explicitly. In particular, the
source-loop family implies the growth rate
$q_{r,\ell}=\sum_{k=0}^{\ell-2}r^k$.
\end{remark}

\subsection{Exchange triangles}

When a second completion exists, Corollary~\ref{cor:second-complement}
ensures that the finite-level exchange coefficients stabilize.
We now identify the exchange triangle over $A$ and show that its
sufficiently high truncations are the corresponding finite-level
exchange triangles. Right approximations and right minimality are
understood in the dual sense to left approximations and left
minimality, as defined in Subsection~\ref{sec:silt-complete}.

\begin{theorem}[Exchange triangles and truncation]
\label{thm:exchange-triangles}
Let
\[
    U=\bigoplus_{i=1}^{n-1}U_i
\]
be a basic almost complete two-term presilting complex with each $U_i$
indecomposable, and
assume that $U\oplus X$ and $U\oplus Y$ are its two distinct
basic two-term silting completions, with $X,Y$ indecomposable.
Label them so that $U\oplus X$ is the Bongartz completion
and $U\oplus Y$ is the Bongartz co-completion.

Let $a_i(\ell)$ be the exchange coefficients associated with
$X$ in Theorem~\ref{thm:exchange-coefficients}, and set
\[
    a_i=\lim_{\ell\to\infty}a_i(\ell).
\]
Then there exists an exchange triangle
\begin{equation}\label{eq:exchange-triangle}
    X\xlongrightarrow{f}U'\xlongrightarrow{h}Y\longrightarrow X[1],
    \qquad U'\in\add U,
\end{equation}
in which $f$ and $h$ are minimal left and right
$\add U$-approximations, respectively, and
\[
   U'\simeq\bigoplus_{i=1}^{n-1}U_i^{\oplus a_i}.
\]

Moreover, for every sufficiently large $\ell$, the truncation
of \eqref{eq:exchange-triangle} is isomorphic to the exchange
triangle associated with the left mutation of
$X_\ell\oplus U_\ell$ at $X_\ell$. In particular, both
truncated approximation maps are minimal.
\end{theorem}

\begin{proof}
By the discussion in Section~\ref{sec:prelim}, $\Kcat$ is
Krull--Schmidt, and direct summands of two-term complexes admit
two-term representatives. Hence, the full subcategory of
two-term complexes is also Krull--Schmidt. Kimura's mutation
theorem \cite[Theorem~1.3(b)]{Kim24} therefore applies.
Since $U\oplus X$ and $U\oplus Y$ are the Bongartz and
Bongartz co-completions, respectively, it yields an exchange
triangle
\[
    X\xlongrightarrow{f}U'\xlongrightarrow{h}Y
    \longrightarrow X[1],
    \qquad U'\in\add U.
\]

We first verify the approximation and minimality assertions.
For every $V\in\add U$, the presilting properties of
$U\oplus X$ and $U\oplus Y$ imply
\[
    \Hom_{\Kcat}(V,X[1])=0,
    \qquad
    \Hom_{\Kcat}(Y,V[1])=0.
\]
Applying $\Hom_{\Kcat}(V,-)$ and
$\Hom_{\Kcat}(-,V)$ to the exchange triangle yields
the exact sequences
\[
    \Hom_{\Kcat}(V,U')
    \longrightarrow \Hom_{\Kcat}(V,Y)
    \longrightarrow \Hom_{\Kcat}(V,X[1])
\]
and
\[
    \Hom_{\Kcat}(U',V)
    \longrightarrow \Hom_{\Kcat}(X,V)
    \longrightarrow \Hom_{\Kcat}(Y[-1],V).
\]
Thus, $h$ is a right $\add U$-approximation and $f$ is
a left $\add U$-approximation.

Since $U'\in\add U$ and both completions are basic, $U'$
has no indecomposable direct summand in common with either
$X$ or $Y$. Consequently, $f$ and $h$ belong to the
categorical radical.

Assume that $t\in\End_{\Kcat}(U')$ satisfies $tf=f$.
Applying $\Hom_{\Kcat}(-,U')$ to the exchange triangle and
using exactness, we obtain
\[
    t-1_{U'}=sh
\]
for some $s:Y\to U'$. Hence,
$t-1_{U'}\in\rad\End_{\Kcat}(U')$, so $t$ is invertible.
Similarly, if $ht=h$, applying
$\Hom_{\Kcat}(U',-)$ yields
\[
    t-1_{U'}=fs
\]
for some $s:U'\to X$. Again, $t$ is invertible.
Therefore, both approximation maps are minimal.

By Proposition~\ref{prop:summands} and
Corollary~\ref{cor:second-complement}, for all sufficiently large $\ell$, the
$\ell$-th truncations of
\[
    U_1,\ldots,U_{n-1},X,Y
\]
remain indecomposable and pairwise non-isomorphic,
$Y_\ell\simeq Y^{(\ell)}$, and all the sequences
$a_i(\ell)$ are constant.
Truncating the exchange triangle yields a triangle
\[
 X_\ell\xlongrightarrow{f_\ell}U'_\ell
 \xlongrightarrow{h_\ell}Y_\ell\longrightarrow X_\ell[1],
 \qquad U'_\ell\in\add U_\ell.
\]
By Lemma~\ref{lem:truncation-presilting}, both
$X_\ell\oplus U_\ell$ and $Y_\ell\oplus U_\ell$
are presilting. The former has $n$ pairwise non-isomorphic
indecomposable summands, and hence is silting by
\cite[Proposition~3.3(b)]{AIR14}. The latter is also
silting, since $Y_\ell\simeq Y^{(\ell)}$, the other
complement of $U_\ell$.

We now repeat the approximation argument at the finite level.
For every $V_\ell\in\add U_\ell$, the presilting properties
imply
\[
    \Hom_{\Kl}(V_\ell,X_\ell[1])=0,
    \qquad
    \Hom_{\Kl}(Y_\ell,V_\ell[1])=0.
\]
Thus, $f_\ell$ and $h_\ell$ are left and right
$\add U_\ell$-approximations, respectively.

Moreover, $U'_\ell\in\add U_\ell$ and the indecomposable
summands of $U_\ell$ are pairwise non-isomorphic to
$X_\ell$ and $Y_\ell$. Hence, $f_\ell$ and $h_\ell$
belong to the categorical radical. The same exactness
argument as above shows that both maps are minimal.

It follows that the truncated triangle is the exchange
triangle associated with the left mutation of
$X_\ell\oplus U_\ell$ at $X_\ell$.
Indeed, minimal left $\add U_\ell$-approximations of
$X_\ell$ are unique up to isomorphism. An isomorphism
between their middle terms, compatible with the maps
from $X_\ell$, extends by the morphism axiom for
triangles to an isomorphism of their cones. This proves
the asserted identification.

Finally, consider the Krull--Schmidt decomposition of $U'$:
\[
    U'\simeq\bigoplus_{i=1}^{n-1}U_i^{\oplus c_i}.
\]
For every sufficiently large $\ell$, the truncated
exchange triangle and isomorphism $Y_\ell\simeq Y^{(\ell)}$ yield
\[
 g(Y^{(\ell)})
 =-g(X_\ell)+
   \sum_{i=1}^{n-1}c_i g((U_i)_\ell).
\]
On the other hand, by
Theorem~\ref{thm:exchange-coefficients} and
Lemma~\ref{lem:truncation-presilting},
\[
 g(Y^{(\ell)})
 =-g(X_\ell)+
   \sum_{i=1}^{n-1}a_i(\ell)g((U_i)_\ell).
\]
Since the vectors
\[
 g(X_\ell),g((U_1)_\ell),\ldots,g((U_{n-1})_\ell)
\]
form a $\ZZ$-basis by Theorem~\ref{thm:gfan}, comparing coefficients yields
\[
    c_i=a_i(\ell)
    \qquad(1\le i\le n-1)
\]
for every sufficiently large $\ell$.
Hence, the sequences $a_i(\ell)$ are eventually constant. Therefore,
we conclude that
\[
    c_i=\lim_{\ell\to\infty}a_i(\ell)=a_i.
\]
This completes the proof.
\end{proof}

Together, these results distinguish the existence of finite-level
complements from the existence of a second complement over $A$.
The finite-level exchange triangles always exist; when the second
completion exists, their middle terms have stabilized multiplicities
and are obtained by truncating the exchange triangle over $A$ at
every sufficiently high level.

\section*{Acknowledgements}
The third author thanks Sota Asai, Yuta Kimura, and Yuya Mizuno for helpful discussions during the early stages of this project.

The first author was partially supported by the National Natural Science Foundation of China (grant no.~12571038).
The research of the second author was partially supported by a grant from IPM. The third author was supported by JSPS KAKENHI Grant Number JP21K13761.

\section*{Declaration of generative AI and AI-assisted technologies}

During the preparation of this manuscript, ChatGPT (OpenAI) was used to assist with reviewing mathematical arguments, developing illustrative examples, and suggesting improvements to the exposition. The authors are responsible for verifying the mathematical correctness and for the final content of the manuscript.

\end{document}